\documentclass[11pt]{article}
\usepackage[a4paper,margin=25mm]{geometry}
\usepackage{lmodern}
\usepackage{authblk}

\usepackage{amsmath,amssymb,amsthm,booktabs}
\usepackage[hidelinks]{hyperref}
\usepackage{microtype}
\newtheorem{theorem}{Theorem}[section]
\newtheorem{lemma}[theorem]{Lemma}
\newtheorem{proposition}[theorem]{Proposition}

\newtheorem{remark}[theorem]{Remark}

\usepackage{xcolor}

\title{A constructive solution to Iglehart’s moment problem in the
G/G/1 queue}

\author[1]{Onno Boxma}
\author[2]{Royi Jacobovic\thanks{The research of Royi Jacobovic was supported
by Israel Science Foundation under grant No.~3739/24.
}}
\author[3,4]{Michel Mandjes}

\affil[1]{Department of Mathematics and Computer Science,
Eindhoven University of Technology, The Netherlands}

\affil[2]{Department of Statistics and Operations Research,
School of Mathematical Sciences,
Tel Aviv University, Israel}

\affil[3]{Mathematical Institute,
Leiden University, The Netherlands}

\affil[4]{Korteweg-de Vries Institute for Mathematics,
University of Amsterdam, The Netherlands}\date{\today}
\begin{document}
\maketitle

\begin{abstract}
Motivated by the moment calculations underlying
Iglehart's (1971) functional limit theorems,
we develop a method for evaluating joint moments
of integrated workload powers over a busy period
and the duration of the following idle period
in a stable $G/G/1$ queue.
For finite Erlang-mixture service distributions
with a common rate, we derive an exact recursion
based on finite nonsingular linear systems.
Their coefficient matrix is common to all
workload powers and moment orders, including
the following idle period moment order.
For general service distributions, we establish
a convergent two-stage approximation representing
the target moments as successive limits of
quantities obtained by the recursion. The resulting complete-cycle moments allow
us to evaluate the variance constant in
Iglehart's functional limit theorem for the
integrated workload. We also discuss applications
to stationary workload analysis and insurance
risk models.
\end{abstract}


\section{Introduction}We consider a single-server queue with renewal
arrivals, an unlimited waiting room, and a server
that processes work at unit rate whenever the
system is nonempty. Let $(C_n)_{n\geq1}$ denote
the i.i.d.\ interarrival times and
$(B_n)_{n\geq1}$ the i.i.d.\ service requirements.
The two sequences are independent, with generic
random variables $C$ and $B$, respectively.
We assume that $C$ and $B$ are strictly positive
almost surely and that
\begin{equation}
    0<\mathbb EB<\mathbb EC<\infty.
    \label{stab}
\end{equation}
Under these assumptions, the queue is stable.

The workload is the total amount of unfinished
service in the system. While positive, it
decreases at unit rate between arrivals and
increases by the service requirement brought
by each arrival. When the system is empty,
the workload remains zero until the next arrival.

Let $W_x=\{W_x(t):t\geq0\}$ denote the
right-continuous workload process initialized
at an arrival epoch with $W_x(0)=x>0$.
The time until the next arrival therefore
has the ordinary interarrival time distribution.
The process continues across successive
busy and idle periods.

Let $\tau(x)$ denote the end of the initial
busy period. If an arrival coincides with
workload exhaustion, we record the exhaustion
before adding its service requirement and
assign that arrival to the next busy period.
Accordingly, we define
\[
    \tau(x)
    \equiv
    \inf\{t>0:W_x(t-)=0\},
\]
with $\inf\varnothing=\infty$.
The use of the left limit accounts for
a possible arrival at the instant of
workload exhaustion.

For every nonnegative integer $a$, consider
the accumulated workload functional
\[
    Z_a(x)
    \equiv
    \int_0^{\tau(x)}
    W^a_x(t)\,\mathrm{d}t.
\]
Although $W_x$ continues after $\tau(x)$,
the functional $Z_a(x)$ includes only the
initial busy period.
In particular, $Z_0(x)=\tau(x)$ is its
duration, whereas $Z_1(x)$ is the area
under the workload process during that
period. Higher powers assign greater
weight to periods of high workload.

Let $B_0$ have the same distribution as $B$,
independently of the subsequent interarrival
and service times. Write
\[
    Z_a\equiv Z_a(B_0),
    \qquad a=0,1,2,\ldots,
\]
for the functional over a busy period
initiated by a customer with service
requirement $B_0$. Whenever several
functionals appear in a joint moment,
they are evaluated along the same
workload trajectory.

Let $I(x)$ denote the duration from
$\tau(x)$ to the first arrival at or after
$\tau(x)$, and write $I\equiv I(B_0)$.
Thus $I(x)=0$ if an arrival coincides
with workload exhaustion.
The complete cycle from one arrival
initiating a busy period to the next
has duration
\[
    T_{\mathrm{cyc}}=\tau+I,
    \qquad \tau\equiv Z_0.
\]

These cycle quantities appear in the
functional central limit theorem for
the integrated workload. Set
\[
    \bar w
    \equiv
    \frac{\mathbb EZ_1}
         {\mathbb ET_{\mathrm{cyc}}}
    =\mathbb EW_\infty,
\]
where $W_\infty$ has the stationary workload
distribution at an arbitrary time.
The workload component of
Iglehart's~\cite[Theorem~4.1(c)]{Iglehart1971}
functional central limit theorem gives
\[
    \left\{
    \frac{
        \int_0^{ut}W_x(s)\,\mathrm{d}s
        -ut\bar w
    }{\sqrt u}
    :0\leq t\leq1
    \right\}
    \Rightarrow
    \left\{
        \sqrt{v_W}\,\mathcal B(t)
        :0\leq t\leq1
    \right\},
    \qquad u\to\infty,
\]
where $\mathcal B$ is standard Brownian
motion and
\[
    v_W
    \equiv
    \frac{
        \mathbb E(Z_1-\bar wT_{\mathrm{cyc}})^2
    }{\mathbb ET_{\mathrm{cyc}}}.
\]
Here $\Rightarrow$ denotes weak convergence
in $C([0,1])$ equipped with the uniform
topology.
Sufficient moment conditions are
$\mathbb EZ_1^2<\infty$ and
$\mathbb ET_{\mathrm{cyc}}^2<\infty$;
under these conditions, the convergence
also follows from the general theorem
for cumulative processes of Glynn and
Whitt~\cite[Theorem~1]{Glynn1993}.
The limit is nondegenerate when $v_W>0$.
It holds for every fixed initial workload
$x>0$, which changes only the distribution
of the first cycle; see
Iglehart~\cite[Section~7, remark~(ii)]{Iglehart1971}.

Although this representation identifies
the variance constant, evaluating it
requires the moments appearing in its
numerator and denominator. Indeed,
substituting $T_{\mathrm{cyc}}=\tau+I$
gives
\begin{equation}\label{eq: variance}
\begin{aligned}
    v_W
    =
    \frac{1}{\mathbb E\tau+\mathbb EI}
    \Bigl[
        &\mathbb EZ_1^2
        -2\bar w
        \bigl(
            \mathbb EZ_1\tau
            +\mathbb EZ_1I
        \bigr)+\bar w^2
        \bigl(
            \mathbb E\tau^2
            +2\mathbb E\tau I
            +\mathbb EI^2
        \bigr)
    \Bigr].
\end{aligned}
\end{equation}
Thus the following idle period contributes
to the variance constant even though the
workload is zero throughout that period.

Iglehart~\cite[Section~7, remark~(v)]{Iglehart1971}
identified the computation of the variance
constants in his limit theorems as an open
problem which is difficult to solve. To the best of our knowledge, constructive
methods for evaluating the variance constant
associated with the integrated workload have
previously been available only for Poisson
arrivals; see Cohen~\cite{Cohen1978} and,
more recently, Glynn, Jacobovic and
Mandjes~\cite{Glynn2025}.
The corresponding problem under general
renewal arrivals has remained open.

\subsection{Contribution}

We develop a constructive method for evaluating
the joint moments
\begin{equation}
    \mathbb EZ_i^jZ_k^\ell I^r,
    \qquad
    i,k,j,\ell,r\geq0,
    \qquad j+\ell+r\geq1.
    \label{eq: functionals}
\end{equation}
This family includes moments of the
busy period duration, the area under
the workload process during that busy
period, the duration of the following
idle period, and products involving
higher integrated workload powers.
In particular, our method provides
a constructive solution to the
moment-evaluation problem underlying
Iglehart's functional central limit
theorem for the integrated workload.
Our contribution consists of two
complementary results.

First, when service times follow a finite
mixture of Erlang distributions with
a common rate, we derive an exact recursion
for the Laplace transforms, with respect
to the initial workload, of the corresponding
joint moments.
For each fixed idle period moment order $r$,
the recursion proceeds in the total
workload-functional moment order $j+\ell$.
At each step, a finite nonsingular linear
system determines the unknown constants.
Its coefficient matrix depends only on
the interarrival time and service time
distributions and is common to all workload
powers and moment orders, including $r$.
The unconditional joint moments follow
directly from these constants, without
Laplace-transform inversion.

Second, we extend the scope of the exact
recursion through a convergent approximation
for general service time distributions.
The common-rate Erlang-mixture structure
provides a tractable basis for exact computation,
while the approximation theorem establishes
convergence of the target joint moments
for general service laws under the stated
assumptions.

The construction first approximates the
service requirements from below by bounded,
atomless variables and then approximates
each bounded law by finite Erlang mixtures
with a common rate.
The target joint moments are represented
as successive limits of quantities computed
by the exact recursion.
For workload functionals alone, this
approximation requires neither positive
exponential service time moments nor
higher interarrival time moments.
For products involving $I^r$, with $r\geq1$,
we prove convergence under the sufficient
conditions
\[
    \mathbb EB^{d+1}<\infty,
    \qquad
    \mathbb EC^r<\infty,
\]
with $d\equiv(i+1)j+(k+1)\ell$. 

More broadly, the combination of exact
recursive computation for Erlang-mixture
inputs and a convergent approximation
for general input distributions may
provide a useful approach to moment
calculations for other functionals
accumulated up to first-passage or
regeneration times.

\subsection{Existing literature}

Cohen~\cite{Cohen1978} derived the second
moment of the busy period workload area
in the $M/G/1$ queue. His joint downcrossing
formula, Eq.~(2.28), also allows the mixed
moment $\mathbb EZ_1\tau$ to be evaluated.
Since the following idle period is
exponentially distributed and independent
of the preceding busy period functionals,
these results allow the variance constant
in Iglehart's theorem for the integrated
workload to be evaluated in the $M/G/1$ model.

Borovkov, Boxma and
Palmowski~\cite{Borovkov2003} investigated
the distribution of the busy period
workload area $Z_1$ under general renewal
arrivals. Their results include tail
asymptotics and a sequential approximation
of its Laplace-Stieltjes transform.
For the $M/M/1$ queue, they obtained
an explicit expression for this transform
in terms of Whittaker functions.
They also studied moment finiteness
and limit theorems for the accumulated
workload.
More recently, Glynn, Jacobovic and
Mandjes~\cite{Glynn2025} developed a
recursive procedure for computing joint
moments $\mathbb EZ_i^jZ_k^\ell$
in a spectrally positive L\'evy setting
that includes the $M/G/1$ queue.

The moments of the following idle period
have also been studied.
For the $G/M/1$ queue, the distributional
formulas of Niu and
Cooper~\cite{NiuCooper1989} allow these
moments to be obtained by integration.
Their results also characterize the joint
distribution of the busy period duration
and the following idle period. In addition,  Adan, Boxma and Perry~\cite{AdanBoxmaPerry2005}
derived the joint Laplace-Stieltjes transform
of $\tau$ and $I$ in the $G/M/1$ queue including the case of an
exceptional first service time. For the $G/G/1$ queue,
Li~\cite{Li1997} developed an approximation
method based on an integral equation
for the idle period distribution,
including numerical evaluations of its
first two moments.

These studies cover several components
and special cases of the joint moments
in \eqref{eq: functionals}.
To the best of our knowledge, however,
a general constructive method covering
this family under general renewal arrivals and general service times
has remained unavailable.
The present work develops such a framework,
combining an exact recursion for common-rate
mixed Erlang services with a convergent
approximation for general service
distributions under suitable moment
conditions.

\subsection{Further applications}
Beyond the variance constant discussed above,
our results have applications to stationary
workload analysis in stable $G/G/1$ queues
and to renewal insurance risk models.
Busy period functionals yield stationary
workload moments, which in turn provide
Taylor approximations to the stationary
workload transform with explicit remainder
bounds.
In insurance models, the same functionals
describe the duration of a deficit and
its accumulated severity before recovery. Below we elaborate on both applications.
\paragraph{Stationary workload moments and transform.}
Busy period functionals determine stationary
workload moments in a stable $G/G/1$ queue.
Arrivals initiating busy periods are
regenerative epochs of the workload process,
whereas the beginnings of idle periods
generally are not.
Each busy period is independent of its
preceding idle period, but each idle period may depend on its preceding busy period.

Let $W_\infty$ have the stationary workload
distribution at an arbitrary time, write
$\tau=Z_0$, and set
$\rho=\mathbb EB/\mathbb EC$.
The regenerative ratio formula, together
with the stationary busy fraction $\rho$, gives
\[
    \mathbb EW_\infty^a
    =
    \rho\,\frac{\mathbb EZ_a}{\mathbb E\tau},
    \qquad a\geq1.
\]
Here $0<\mathbb E\tau<\infty$ and
$0<\mathbb ET_{\mathrm{cyc}}<\infty$.
The identity remains valid when
$\mathbb EZ_a=\mathbb EW_\infty^a=\infty$.

Furthermore, these moments can be used
to construct approximations and bounds
for $\varphi(s)\equiv\mathbb Ee^{-sW_\infty}$, $s>0$. In particular, Taylor
approximations admit explicit remainder
bounds: for every nonnegative integer $r$
such that $\mathbb EW_\infty^{r+1}<\infty$,
\[
    \left|
    \varphi(s)
    -
    \sum_{a=0}^{r}
    \frac{(-s)^a}{a!}\mathbb EW_\infty^a
    \right|
    \leq
    \frac{\rho s^{r+1}}{(r+1)!}
    \frac{\mathbb EZ_{r+1}}{\mathbb E\tau},
    \qquad s\geq0.
\]

\paragraph{Insurance risk models.}
Workload functionals also describe the
duration and severity of a deficit in
a renewal insurance risk model.
Consider the surplus process
\[
    R_u(t)
    =
    u+t-\sum_{v=1}^{N(t)}B_v,
    \qquad t\geq0,
\]
where $u\geq0$ is the initial reserve,
the premium rate is normalized to one,
$B$ denotes a generic claim size,
and $N(t)$ counts claims arriving according
to a renewal process with interarrival
times distributed as $C$.
Our stability assumption corresponds to
the net profit condition
$\mathbb EB<\mathbb EC$.

Define the ruin time by
\[
    \sigma_u
    \equiv
    \inf\{t\geq0:R_u(t)<0\},
\]
and, on $\{\sigma_u<\infty\}$, let
$\Delta_u=-R_u(\sigma_u)$ be the deficit
at ruin.
Conditional on ruin and $\Delta_u=x$,
the subsequent deficit process, stopped
upon recovery, has the law of $W_x$.
Indeed, ruin occurs at a claim epoch,
after which the future interarrival times
and claim amounts are independent of the past.
As in our workload model, if recovery
coincides with a claim arrival, recovery
is recorded before that claim is added.

Let $H_u$ denote the duration from ruin
to this first recovery, and define
\[
    D_a
    \equiv
    \int_0^{H_u}
    [-R_u(\sigma_u+t)]^a\,\mathrm{d}t,
    \qquad a\geq0.
\]
Thus $D_0=H_u$ is the recovery duration,
while $D_1$ is the \textit{area in red},
also called the cost of recovery.
Picard~\cite{Picard1994} derived its
expectation in the classical
Cram\'er--Lundberg model using a martingale
approach, while Lkabous and
Wang~\cite{LkabousWang2023} obtained
expressions for this expectation in terms
of scale functions for spectrally negative
L\'evy risk processes.

For fixed nonnegative integers $i,k$, write
\[
    M_{j,\ell}(x)
    \equiv
    \mathbb EZ^j_i(x)Z^\ell_k(x),
    \qquad j,\ell\geq0,\quad j+\ell\geq1,
\]
where both functionals are evaluated along
the same workload trajectory.
Conditioning on the deficit at ruin gives,
whenever $\mathbb P(\sigma_u<\infty)>0$,
\[
    \mathbb E[D_i^jD_k^\ell
        \mid \sigma_u<\infty]
    =
    \int_{(0,\infty)}
    M_{j,\ell}(x)\,
    \mathbb P\bigl(
        \Delta_u\in\mathrm{d}x
        \mid \sigma_u<\infty
    \bigr).
\]
This extends the interpretation discussed
by Glynn, Jacobovic and
Mandjes~\cite[Section 1.2]{Glynn2025} to renewal claim arrivals. For finite Erlang-mixture claim distributions
with a common rate, our recursion determines
the Laplace transform of $M_{j,\ell}(x)$
with respect to the initial deficit $x$.
Evaluating the conditional deficit-functional
moments above additionally requires the
conditional deficit-at-ruin distribution
and inversion of this transform.
For general claim distributions,
Erlang-mixture approximations provide
a possible computational approach,
but convergence of the resulting
conditional deficit-functional moments
requires further justification.

\subsection{Organization of the paper}
The paper is organized as follows.
Section~\ref{sec:approximation} presents
the approximation construction and the
associated moment-convergence theorem.
Section~\ref{sec:main-result} develops the
exact recursion for Erlang-mixture service
times, including the common kernel and
the non-singular linear systems.
Section~\ref{sec:GM1} illustrates the method
for the $G/M/1$ queue. Section~\ref{sec: proof approximation}
provides the proofs of the approximation
results of Section~\ref{sec:approximation}, while Section~\ref{sec: ME proof}
contains the proofs of the auxiliary results of Section~\ref{sec:main-result}
underlying the exact recursion.
Section~\ref{sec: conclusion} concludes
the paper.

\subsection{Notation}
Write $\mathbb C_+=\{\omega\in\mathbb C:
\Re\omega>0\}$, $x\wedge y=\min\{x,y\}$,
and $\mathbf1_E$ for the indicator of $E$.
The ceiling function is denoted by
$\lceil\cdot\rceil$. We distinguish derivatives $f^{(v)}$
from powers $f^v$, and moments
$\mathbb E^vX\equiv\mathbb EX^v$ from powers of the mean
$(\mathbb EX)^v$.
We write $\Rightarrow$ for weak convergence,
also called convergence in distribution
for random variables.

The indices $i,k$ denote workload powers,
$j,\ell$ their moment orders, and $r$ the
following idle period moment order.
Dependence on the fixed powers $i,k$
is suppressed.
We adopt $0^0=1$, $\inf\varnothing=\infty$,
and interpret empty sums as zero.
Conditional-expectation identities hold
almost surely.

\section{Approximation of general service time distributions}
\label{sec:approximation}

Finite mixtures of Erlang distributions
with a common rate provide the structure
needed for the exact recursion developed
in the next section.
Here we show how this tractable service time
class also provides a basis for approximating
joint moments of workload functionals and
the following idle period duration in a
general $G/G/1$ queue.
Together, the exact recursion and the
approximation result yield a constructive
method whose scope extends to general
service time distributions.

The classical Erlang-mixture approximation
of Tijms~\cite[Section~2.9]{Tijms1994}
shows that mixtures of Erlang distributions
with a common rate can approximate any
probability distribution on $(0,\infty)$
in the sense of weak convergence. The common rate may vary along the
approximating sequence.
However, weak convergence of service time
distributions alone does not guarantee
convergence of the joint moments considered
here.
We therefore use a two-stage construction:
first approximate the service requirements
from below by bounded, atomless variables,
and then approximate each bounded law by
finite Erlang mixtures with a common rate.
Under the conditions stated below, we
establish convergence of the target joint
moments.
The construction requires no positive
exponential moment of the target service time
distribution.
Moments involving the following idle period
require additional moment conditions.

\paragraph{The assumptions of this section.} 
The service requirements and interarrival times
are strictly positive almost surely, their
sequences are independent, and \eqref{stab} holds.
For each idle period moment order $r$ considered,
we assume $\mathbb EC^r<\infty$, a condition
that is automatic when $r=0$.
Each busy period starts with an independent
service requirement distributed as $B$.
An arrival coinciding with workload exhaustion
starts the next busy period, with an intervening
idle period of duration zero.

The proofs of the claims in this section are deferred to
Section~\ref{sec: proof approximation}.

\subsection{Construction of the approximating models}

Let $U$ be uniformly distributed on $(0,1)$,
independently of $B$. For each integer
$L\geq2$, define
\begin{equation*}
    \widehat B^{[L]}
    \equiv
    (B\wedge L)\left(1-\frac UL\right).
\end{equation*}
Then
\[
    0<\widehat B^{[L]}\leq B\wedge L,
    \qquad
    \widehat B^{[L]}\uparrow B
    \quad\mathbb P\text{-a.s. as }L\to\infty.
\]
The smoothing factor makes the distribution
atomless. Indeed, conditional on $B$,
$\widehat B^{[L]}$ is uniformly distributed on
\[
    \left(
        (B\wedge L)(1-L^{-1}),
        B\wedge L
    \right).
\]
This avoids simultaneous arrival and workload
exhaustion in the bounded models, even when
the target service and interarrival laws
have atoms.

For every $L$, the queue with service law
$\widehat B^{[L]}$ is stable, since
\[
    \mathbb E\widehat B^{[L]}
    \leq\mathbb EB<\mathbb EC.
\]
Write $\widehat Z_a^{[L]}$ for its
workload functionals,
$\widehat\tau^{[L]}=\widehat Z_0^{[L]}$
for its initial busy period duration,
and $\widehat I^{[L]}$ for the duration
of the following idle period.
The initial service requirement has law
$\widehat B^{[L]}$, independently of the
subsequent interarrival and service times.

We next approximate this bounded service law
by finite Erlang mixtures. For each positive
integer $n$, set
\[
    K_{L,n}
    \equiv
    \left\lceil n\widehat B^{[L]}\right\rceil.
\]
Conditional on $\widehat B^{[L]}$, let
$B^{[L,n]}$ be Erlang distributed with
$K_{L,n}$ phases and rate $n$.
Since $1\leq K_{L,n}\leq nL$, its
unconditional density is
\begin{equation*}
    f_{L,n}(y)
    =
    \sum_{h=1}^{nL}
    p_{L,n,h}
    \frac{n^h}{(h-1)!}
    y^{h-1}e^{-ny},
    \qquad y>0,
\end{equation*}
where
\[
    p_{L,n,h}
    \equiv
    \mathbb P(K_{L,n}=h).
\]
Components with zero mixing weight are
omitted. Thus $B^{[L,n]}$ belongs to the
class of finite Erlang mixtures with a
common rate.

\begin{proposition}
\label{prop: approximation}
For each fixed integer $L\geq2$,
\[
    B^{[L,n]}\longrightarrow\widehat B^{[L]}
    \qquad\text{in }\mathbb L^2
    \quad\text{as }n\to\infty.
\]
Consequently, convergence also holds
in $\mathbb L^1$ and in distribution.
\end{proposition}
For each fixed $L$,
Proposition~\ref{prop: approximation}
implies that the queues with service law
$B^{[L,n]}$ are stable for all sufficiently
large $n$.
Write $Z_a^{[L,n]}$ for their workload
functionals,
$\tau^{[L,n]}=Z_0^{[L,n]}$ for their
initial busy period duration,
and $I^{[L,n]}$ for the duration of
the following idle period.
The initial service requirement is drawn
independently from the same law
$B^{[L,n]}$.
\begin{remark}\normalfont
Proposition~\ref{prop: approximation}
concerns only the service time construction
and requires no assumptions on the
interarrival time distribution.
The condition $\mathbb EC^r<\infty$
is used later to control moments involving
the following idle period.
\end{remark}

\begin{remark}\normalfont
Writing $F_L$ for the distribution function
of $\widehat B^{[L]}$, the approximating
distribution function is
\[
    F_{L,n}(y)
    =
    \sum_{h=1}^{nL}
    \bigl[F_L(h/n)-F_L((h-1)/n)\bigr]
    G_{h,n}(y),
    \qquad y\geq0,
\]
where $G_{h,n}$ is the Erlang distribution
function with $h$ phases and rate $n$.
Thus the coupling produces the same
approximating distributions as the
classical approximation of
Tijms~\cite[Section~2.9]{Tijms1994},
with grid spacing $1/n$. We are not aware of an explicit description
of this coupling in the literature.
\end{remark}

\subsection{Approximation of joint moments}

The next theorem distinguishes moments
of workload functionals alone from those
also involving the following idle period.
It is stated under the assumptions of
this section, including
$\mathbb EC^r<\infty$, whose role in
the proof is explained in
Remark~\ref{remark: moments roles}.

\begin{theorem}[Approximation by finite Erlang mixtures]
\label{thm:general-service-approximation}
Under the assumptions of this section, fix nonnegative integers $i,k,j,\ell,r$
with $j+\ell+r\geq1$, and set $d\equiv(i+1)j+(k+1)\ell$. 

For each fixed $L$, the joint moments
in the Erlang-mixture models satisfy
\[
\begin{aligned}
    &\lim_{n\to\infty}
    \mathbb E
        (Z_i^{[L,n]})^j
        (Z_k^{[L,n]})^\ell
        (I^{[L,n]})^r=
    \mathbb E
        (\widehat Z_i^{[L]})^j
        (\widehat Z_k^{[L]})^\ell
        (\widehat I^{[L]})^r
    <\infty.
\end{aligned}
\]
Moreover,  as $L\to\infty$, we have:
\[
    \widehat Z_a^{[L]}\uparrow Z_a
    \quad\text{for every }a\geq0,
    \qquad
    \widehat I^{[L]}\longrightarrow I,
    \quad\mathbb P\text{-a.s.}
\]
In particular, if $r=0$, or if $r\geq1$ and
$\mathbb EB^{d+1}<\infty$, then
\begin{equation*}
\begin{aligned}
    \mathbb EZ_i^jZ_k^\ell I^r
    =
    \lim_{L\to\infty}\lim_{n\to\infty}
    \mathbb E
        (Z_i^{[L,n]})^j
        (Z_k^{[L,n]})^\ell
        (I^{[L,n]})^r.
\end{aligned}
\end{equation*}
For $r=0$, this equality holds in
$[0,\infty]$.
For $r\geq1$, the stated moment conditions
ensure that the target moment is finite.
\end{theorem}

\begin{remark}\label{remark: moments roles}\normalfont
The two approximation limits require
different arguments.
At each fixed $L$, boundedness of the
target service requirements provides
the moment control needed for the
Erlang approximation.
When $r=0$, the outer limit follows
by monotone convergence. When $r\geq1$, the idle period durations
need not be monotone in $L$.
The outer limit instead follows by
dominated convergence, using
$\mathbb EB^{d+1}<\infty$ and
$\mathbb EC^r<\infty$.
The fixed-$L$ argument also requires
control of the idle period tails.
No exponential bound uniform in $L$
is needed.
\end{remark}

\begin{remark}\normalfont
For each fixed truncation level $L$,
Whitt's~\cite[Theorem~3.1]{Whitt1974}
continuity theorem yields weak convergence
of the associated workload processes
in the Skorokhod $J_1$ topology.
This result alone, however, does not
establish the moment convergence asserted
in the theorem.
First, the functionals considered here
depend on the end of the initial busy
period and the following idle period,
so continuity of these cycle endpoints
must also be verified.
Second, weak convergence does not imply
convergence of unbounded joint moments;
additional integrability estimates are
needed.
Finally, Whitt's results do not supply
the moment control required to remove
the service truncation as $L\to\infty$.
Our proof addresses these points through
a direct coupling argument and the
necessary moment bounds.
\end{remark}

\begin{remark}\normalfont
Theorem~\ref{thm:general-service-approximation}
uses successive limits and does not
assert that they may be interchanged.
It establishes convergence without
providing an explicit approximation-error
bound.
Although the bounded-model workload
functionals increase to their target
values, neither the corresponding
idle periods nor their mixed products
need be monotone in $L$.
The Erlang-mixture approximations
need not be monotone either.
\end{remark}

The next proposition gives necessary
and sufficient conditions for the
finiteness of workload-functional moments,
and sufficient conditions for joint
moments also involving the following
idle period. 
\begin{proposition}[Moment conditions]
\label{cor:general-service-moment-criterion}
Under the assumptions of this section,
let $i,k,j,\ell$ be nonnegative integers
and set $d\equiv(i+1)j+(k+1)\ell$. 

If $j+\ell\geq1$, then
\[
    \mathbb EZ_i^jZ_k^\ell<\infty
    \quad\Longleftrightarrow\quad
    \mathbb EB^d<\infty.
\]
For every integer $r\geq1$, the conditions
\[
    \mathbb EB^{d+1}<\infty,
    \qquad
    \mathbb EC^r<\infty
\]
are sufficient for
\[
    \mathbb EZ_i^jZ_k^\ell I^r<\infty.
\]
The latter conditions also cover the
pure idle period moments, obtained
by taking $j=\ell=0$.
They are not asserted to be necessary
for general mixed moments.
\end{proposition}

\begin{remark}\normalfont For moments involving only workload
functionals, the criterion follows
by comparison with powers of the initial
service requirement and the busy period
duration, together with the classical
busy period moment criterion; see
Foss and Sapozhnikov
\cite[Example~1]{FossSapozhnikov2004}.
Products involving $I$ require an
additional argument controlling the
interarrival interval in which the
busy period ends.
\end{remark}

The approximation theorem represents
the stated joint moments in a general
$G/G/1$ queue as successive limits of
moments in queues with finite Erlang-mixture
service distributions, each with a common
rate.
The next section develops an exact recursion
for these approximating models, based on
finite nonsingular linear systems whose
coefficient matrix is shared by all
workload powers and moment orders
within each model.

\section{A recursive method for Erlang-mixture service times}
\label{sec:main-result}
We now develop an exact recursion for joint
moments of integrated workload powers and
the duration of the idle period following
the initial busy period.
Arrivals form a renewal process with
interarrival times distributed as $C$.
For convenience, we write
$C(t)\equiv\mathbb P(C\leq t)$ for its
distribution function.
\paragraph{The assumptions of this section.} As in the previous section, we assume
that $C$ is positive and $\mathbb EC^r<\infty$ for each
idle period moment order $r$ considered;
this moment condition is automatic when $r=0$.
In addition, the service time density is
\begin{equation}
 f_B(y)\equiv\sum_{\iota=1}^{K}
 p_\iota\frac{\zeta^{n_\iota+1}}{n_\iota!}
 y^{n_\iota}e^{-\zeta y},\qquad y>0,
 \label{eq:service-density}
\end{equation}
where $\zeta>0$, $p_\iota>0$, $\sum_\iota p_\iota=1$, and
$0\leq n_1<\cdots<n_K$ are integers. The interarrival and service
sequences are independent and satisfy~\eqref{stab}.\newline \newline
Write
\[
 \gamma(\omega)\equiv\mathbb Ee^{-\omega C},\qquad
 \omega\in\mathbb C_+,\qquad m\equiv n_K+1,
\]
and fix workload powers $i,k\geq0$ and an idle period moment order $r\geq0$. Define
\[
 M_{j,\ell,r}(x)\equiv\mathbb EZ_i^j(x)Z_k^\ell(x) I^r(x),
 \qquad j,\ell\geq0,
\]
with $M_{0,0,0}(x)=1$, recall that $d=(i+1)j+(k+1)\ell$ and put 
\[
\chi_{j,\ell}\equiv(i+1)^j(k+1)^\ell.
\]
All factors are evaluated along the same workload trajectory. Although
the workload process continues across cycles, $Z_a(x)$ includes only
the initial busy period and $I(x)$ is the idle period immediately
following it. An arrival coinciding with exhaustion starts the next
busy period, so $I(x)=0$ on that event.

The Laplace transform with respect to the initial workload is
\begin{equation*}
 H_{j,\ell,r}(\omega)\equiv\int_0^\infty
 e^{-\omega x}M_{j,\ell,r}(x)\,\mathrm dx,
 \qquad \omega\in\mathbb C_+.
\end{equation*}
The dependence on $i,k$ is suppressed. When $r=0$, we also use the
shorter notation $M_{j,\ell}\equiv M_{j,\ell,0}$ and similarly for the
transforms introduced below. The known base transform is
$H_{0,0,0}(\omega)=1/\omega$.

For each fixed $r$, the recursion proceeds in $j+\ell$. At every step,
a finite linear system determines the constants 
\[
 h_{j,\ell,r,v}\equiv H_{j,\ell,r}^{(v)}(\zeta),
 \qquad 0\leq v<m.
\]
For $r=0$, we also write $h_{j,\ell,v}=h_{j,\ell,0,v}$, consistently
with the shorter workload-only notation.
The coefficient matrix is independent of $i,k,j,\ell,r$. Averaging
over the independent initial service requirement $B_0\sim B$ then gives
\begin{equation}
 \mathbb EZ_i^jZ_k^\ell I^r
 =\sum_{\iota=1}^{K}
 p_\iota\frac{\zeta^{n_\iota+1}(-1)^{n_\iota}}{n_\iota!}
 h_{j,\ell,r,n_\iota}.
 \label{eq:main-joint-moments}
\end{equation}
For $r\geq1$, the recursion starts with the pure idle moment
$M_{0,0,r}$; for $r=0$, it starts from the known function $M_{0,0,0}=1$. 
Proofs of the auxiliary results are given in
Section~\ref{sec: ME proof}.

\subsection{The first-arrival decomposition}

For every integer $a\geq0$, write
\[
 g_a(x,t)\equiv\int_0^t(x-u)^a\,\mathrm du
 =\frac{x^{a+1}-(x-t)^{a+1}}{a+1},\qquad 0\leq t\leq x.
\]
This is the contribution accumulated while the workload decreases
from $x$ to $x-t$ without an intervening arrival. Write $C=C_1$ and
$B=B_1$ for the first interarrival time and its service requirement.
On $\{C\geq x\}$,
\[
 \tau(x)=x,\qquad I(x)=C-x,\qquad
 Z_a(x)=\frac{x^{a+1}}{a+1}.
\]
On $\{C<x\}$, let $V_a(x)$ denote the remaining contribution to
$Z_a(x)$ after the arrival, and set $V_a(x)=0$ on $\{C\geq x\}$.
The renewal property gives the conditional
joint law
\[
 (V_i(x),V_k(x),I(x))
 \ \overset{\mathrm d}=
 (Z_i(x-C+B),Z_k(x-C+B),I(x-C+B)),
\]
given $C,B$ on this event, with the functions on the right evaluated
in a fresh queue with the indicated initial workload. In particular,
for all $p,q\geq0$,
\[
 \mathbb E[\mathbf1_{\{C<x\}}V_i^p(x)V_k^q(x) I^r(x)\mid C,B]
 =\mathbf1_{\{C<x\}}M_{p,q,r}(x-C+B).
\]
The remaining workload integrals and the following idle period must
be kept jointly; they are not assumed independent.

Define
\[
 e_r(x)=\mathbb E(C-x)^r\mathbf1_{\{C\geq x\}},\qquad r\geq0,
\]
where the integrand is zero on $\{C<x\}$.
Splitting according to $C\geq x$ or $C<x$ and expanding both powers gives
\begin{align}
 M_{j,\ell,r}(x)
 ={}&\frac{x^d}{\chi_{j,\ell}}e_r(x)+\sum_{p=0}^{j}\sum_{q=0}^{\ell}\binom jp\binom\ell q
 \mathbb E\mathbf1_{\{C<x\}}
 g_i^{j-p}(x,C)g^{\ell-q}_k(x,C)
 M_{p,q,r}(x-C+B).
 \label{eq:mixed-binomial-decomposition}
\end{align}
Separating the term $(p,q)=(j,\ell)$, define 
\begin{align}\label{eq:psi-definition}
 \psi_{j,\ell,r}(x)
 \equiv{}&\frac{x^d}{\chi_{j,\ell}}e_r(x)+\sum_{\substack{0\leq p\leq j,\ 0\leq q\leq\ell\\p+q<j+\ell}}
 \binom jp\binom\ell q
 \mathbb E\mathbf1_{\{C<x\}}
 g^{j-p}_i(x,C)g^{\ell-q}_k(x,C)
 M_{p,q,r}(x-C+B).
\end{align}
Then
\begin{equation}
 M_{j,\ell,r}(x)=\psi_{j,\ell,r}(x)
 +\mathbb E
     \mathbf1_{\{C<x\}}
     M_{j,\ell,r}(x-C+B).
 \label{eq:mixed-renewal}
\end{equation}
This is a renewal-type equation rather
than a classical renewal equation,
since $x-C+B$ may exceed $x$.
Its structure is particularly suitable
for taking Laplace transforms when $B$
has a finite Erlang-mixture distribution
with a common rate.
As shown below, the transform solution
is determined by a finite nonsingular
linear system.

The recursion proceeds as follows.
Fix the idle period moment order $r$.
We first determine
$M_{0,0,r}(x)=\mathbb EI^r(x)$.
For $r=0$, this function equals one.
For $r>0$, we solve the renewal-type equation
\[
    M_{0,0,r}(x)
    =
    e_r(x)
    +
    \mathbb E\mathbf1_{\{C<x\}}
        M_{0,0,r}(x-C+B).
\]
Here the forcing term $e_r$ is determined
entirely by the interarrival time distribution. Once $M_{0,0,r}$ is known, we determine
$M_{1,0,r}$ and $M_{0,1,r}$.
Their forcing terms involve only the known
function $M_{0,0,r}$ and quantities determined
directly by the interarrival time distribution.
We then determine the functions of order two,
$M_{2,0,r}$, $M_{1,1,r}$, and $M_{0,2,r}$,
using the functions already obtained at
orders zero and one. More generally, suppose that all functions
$M_{p,q,r}$ with $p+q<h$ have been determined.
For each pair $(j,\ell)$ with $j+\ell=h$,
every function appearing in the sum defining
$\psi_{j,\ell,r}$ belongs to this previously
computed collection.
Hence $\psi_{j,\ell,r}$ is known, and we solve
\eqref{eq:mixed-renewal} for $M_{j,\ell,r}$.
All these computations are performed at
the level of Laplace transforms.

\subsection{Laplace transforms and the forcing term}

\begin{lemma}[Finiteness of the mixed-moment transforms]
\label{lem:finite-mixed-transform}
Under the assumptions of this section, fix
nonnegative integers $j,\ell,r$.
For every $ b >0$, there exists a finite
constant $K_ b $, possibly depending on
$i,k,j,\ell,r$, such that
\[
    M_{j,\ell,r}(x)\leq K_b e^{ b  x},
    \qquad x>0.
\]
Consequently,
$H_{j,\ell,r}(\sigma)<\infty$
for every real $\sigma>0$.
\end{lemma}
Define
\[
 R_{j,\ell,r}(\omega)\equiv\int_0^\infty
 e^{-\omega x}\psi_{j,\ell,r}(x)\,\mathrm dx,\quad \omega\in\mathbb C_+ ,
\]
and the service-shift transform
\[
 T_{j,\ell,r}(\omega)\equiv\int_0^\infty e^{-\omega z}
 \int_0^\infty M_{j,\ell,r}(z+y)f_B(y)\,\mathrm dy\,\mathrm dz,\quad\omega\in\mathbb C_+.
\]

To transform the last term
in~\eqref{eq:mixed-renewal}, first express
the expectation as an integral with respect
to the independent variables $C$ and $B$,
using $t$ and $y$ as their integration
variables.
Interchanging the integrals and setting
$z=x-t$ then gives
\begin{align*}
 \int_0^\infty e^{-\omega x}
 \mathbb E
     \mathbf1_{\{C<x\}}
     M_{j,\ell,r}(x-C+B)\,\mathrm dx&=
 \int_0^\infty e^{-\omega x}
 \int_{[0,x)}
 \int_0^\infty
 M_{j,\ell,r}(x-t+y)f_B(y)\,
 \mathrm dy\,\mathrm dC(t)\,\mathrm dx\\
 &=
 \int_{[0,\infty)}e^{-\omega t}\,\mathrm dC(t)
 \int_0^\infty e^{-\omega z}
 \int_0^\infty
 M_{j,\ell,r}(z+y)f_B(y)\,
 \mathrm dy\,\mathrm dz\\
 &=
 \gamma(\omega)T_{j,\ell,r}(\omega),
 \qquad \omega\in\mathbb C_+.
\end{align*}
Indeed, for $\sigma=\Re\omega>0$, the absolute-value integral is bounded
by $H_{j,\ell,r}(\sigma)$, because the forcing term is nonnegative.
Tonelli's theorem first applies to the absolute value, and
Lemma~\ref{lem:finite-mixed-transform} then permits Fubini's theorem.
Thus
\begin{equation}
 H_{j,\ell,r}(\omega)=R_{j,\ell,r}(\omega)
 +\gamma(\omega)T_{j,\ell,r}(\omega),\qquad\omega\in\mathbb C_+.
 \label{eq:mixed-transformed-renewal}
\end{equation}
On the positive real axis,
$R_{j,\ell,r}(\sigma)\geq0$, so
$\gamma(\sigma)T_{j,\ell,r}(\sigma)
\leq H_{j,\ell,r}(\sigma)<\infty$.
Since $\gamma(\sigma)>0$, it follows
that $T_{j,\ell,r}(\sigma)<\infty$.

\begin{lemma}[Analyticity and differentiation]
\label{lem:mixed-transform-analytic}
Under the assumptions of this section, fix
nonnegative integers $j,\ell,r$.
Then $H_{j,\ell,r}$, $R_{j,\ell,r}$ and
$T_{j,\ell,r}$ are analytic in $\mathbb C_+$.
For every nonnegative integer $v$ and
every $\omega\in\mathbb C_+$,
\begin{align*}
 H_{j,\ell,r}^{(v)}(\omega)
 &=
 (-1)^v\int_0^\infty
 x^v e^{-\omega x}M_{j,\ell,r}(x)\,
 \mathrm dx,\\
 T_{j,\ell,r}^{(v)}(\omega)
 &=
 (-1)^v\int_0^\infty
 z^v e^{-\omega z}
 \mathbb EM_{j,\ell,r}(z+B)\,
 \mathrm dz.
\end{align*}
\end{lemma}
\subsubsection{The terminal contribution}
Set $\mu_v=\mathbb EC^v$, with $\mu_0=1$,
and define
\[
    E_r(\omega)
    =
    \int_0^\infty
    e^{-\omega x}e_r(x)\,\mathrm dx,
    \qquad \omega\in\mathbb C_+.
\] 

\begin{lemma}[Transform of the terminal contribution]
\label{lem:terminal-transform}
Under the assumptions of this section, fix
nonnegative integer $r$. For $\omega\in\mathbb C_+$,
\begin{equation*}
 E_0(\omega)=\frac{1-\gamma(\omega)}{\omega},\qquad
 E_r(\omega)=\frac{\mu_r}{\omega}-\frac r\omega E_{r-1}(\omega),
 \quad r\geq1.
\end{equation*}
Furthermore, these functions are analytic, and
\[
 E_r^{(v)}(\omega)=(-1)^v\int_0^\infty
 x^v e^{-\omega x}e_r(x)\,\mathrm dx,\qquad v\geq0.
\]
\end{lemma}
In particular,
\[
 E_1(\omega)=\frac{\mu_1}{\omega}
 -\frac{1-\gamma(\omega)}{\omega^2},\qquad
 E_2(\omega)=\frac{\mu_2}{\omega}
 -\frac{2\mu_1}{\omega^2}
 +\frac{2[1-\gamma(\omega)]}{\omega^3},\quad\omega\in\mathbb{C}_+.
\]
Also, the transform of $x^d e_r(x)/\chi_{j,\ell}$ is therefore
$(-1)^d E_r^{(d)}(\omega)/\chi_{j,\ell}$.

\subsubsection{The lower-order contributions}

Define the coefficients $c_{u,v}^{p,q}$ by the finite expansion
\begin{equation*}
 g_i^p(z+t,t) g_k^q(z+t,t)
 \equiv\sum_{u,v\geq0}c_{u,v}^{p,q}z^u t^v,
\end{equation*}
where
\[
 g_a(z+t,t)=\frac1{a+1}\sum_{u=0}^{a}
 \binom{a+1}{u}z^u t^{a+1-u}.
\]
In particular, $c_{0,0}^{0,0}\equiv1$ and all other coefficients with
$(p,q)=(0,0)$ vanish. Also put 
\begin{equation}\label{eq: GAMMA}
\Gamma_v(\omega)\equiv\mathbb EC^v e^{-\omega C}
 =(-1)^v\gamma^{(v)}(\omega),\qquad v\geq0.
\    
\end{equation}
Exponential damping makes these functions finite and analytic in
$\mathbb C_+$, without requiring the ordinary moments $\mu_v$ to be finite.

Fix a pair $(p,q)$ satisfying
$0\leq p\leq j$, $0\leq q\leq\ell$ and
$p+q<j+\ell$.
The term associated with this pair in
$\psi_{j,\ell,r}(x)$, excluding its binomial
coefficient, is
\[
 a_{p,q,r}(x)
 \equiv
 \mathbb E
   \mathbf1_{\{C<x\}}
   g_i^{j-p}(x,C)g_k^{\ell-q}(x,C)
   M_{p,q,r}(x-C+B).
\]
Define its Laplace transform by
\[
 \mathcal J_{p,q,r}(\omega)
 \equiv
 \int_0^\infty e^{-\omega x}
 a_{p,q,r}(x)\,\mathrm dx,
 \qquad \omega\in\mathbb C_+.
\]
Thus this pair contributes
$\binom jp\binom\ell q\mathcal J_{p,q,r}(\omega)$
to $R_{j,\ell,r}(\omega)$.

Conditioning on $C$, using the independence
of $C$ and $B$, and interchanging the
integrals, as justified by the absolute
integrability established using
Lemma~\ref{lem:finite-mixed-transform},
we set $z=x-t$ to obtain 
\begin{align*}
 \mathcal J_{p,q,r}(\omega)
 =\int_{[0,\infty)}
 e^{-\omega t}\,\mathrm dC(t)
 \int_0^\infty e^{-\omega z}
 &g_i^{j-p}
(z+t,t) g_k^{\ell-q}(z+t,t)\mathbb EM_{p,q,r}(z+B)\,\mathrm dz.
\end{align*}
Here the expectation in the inner integral
is taken with respect to the service
requirement $B$. Expanding the polynomial and differentiating $T_{p,q,r}$ under its
integral gives
\begin{equation*}
 \mathcal J_{p,q,r}(\omega)
 =\sum_{u,v\geq0}c_{u,v}^{j-p,\ell-q}
 \Gamma_v(\omega)(-1)^u T_{p,q,r}^{(u)}(\omega).
\end{equation*}
Note that the integrals are absolutely convergent by the nonnegative renewal-type
equation~\eqref{eq:mixed-renewal} and Lemma~\ref{lem:finite-mixed-transform}; differentiation
is justified by Lemma~\ref{lem:mixed-transform-analytic}.
Taking the Laplace transform of
\eqref{eq:psi-definition} and substituting the expression derived above
for $\mathcal J_{p,q,r}(\omega)$ yields
\begin{align}
 R_{j,\ell,r}(\omega)
 ={}&\frac{(-1)^d}{\chi_{j,\ell}}E_r^{(d)}(\omega)+\sum_{\substack{0\leq p\leq j,\ 0\leq q\leq\ell\\p+q<j+\ell}}
 \binom jp\binom\ell q
 \sum_{u,v\geq0}c_{u,v}^{j-p,\ell-q}
 \Gamma_v(\omega)(-1)^u T_{p,q,r}^{(u)}(\omega).
 \label{eq:explicit-R}
\end{align}
All sums arising from the polynomial expansions
are finite.
To compute $R_{j,\ell,r}$, the formula requires
only the transforms $T_{p,q,r}$ and their
derivatives for pairs $(p,q)$ satisfying
$p+q<j+\ell$.
These transforms have already been determined
at earlier steps of the recursion.
Throughout these steps, the exponent $r$
of the following idle period remains fixed.

\subsection{The common kernel and the linear system}
We now express the service-shift transform
$T_{j,\ell,r}$ in terms of $H_{j,\ell,r}$
and its derivatives at the common Erlang
rate $\zeta$.
Substituting the mixed-Erlang service density given in~\eqref{eq:service-density}
into the definition of $T_{j,\ell,r}$ gives
\[
\begin{aligned}
 T_{j,\ell,r}(\omega)
 =
 \sum_{\iota=1}^{K}
 p_\iota\frac{\zeta^{n_\iota+1}}{n_\iota!}
 \int_0^\infty\int_0^\infty
 &e^{-\omega z}
 M_{j,\ell,r}(z+y) y^{n_\iota}e^{-\zeta y}
 \,\mathrm dy\,\mathrm dz.
\end{aligned}
\]
Observe that for $\sigma=\Re\omega>0$, we have $T_{j,\ell,r}(\sigma)<\infty$.
We may therefore interchange the integrals so
\[
\begin{aligned}
 T_{j,\ell,r}(\omega)
 =
 \sum_{\iota=1}^{K}
 p_\iota\frac{\zeta^{n_\iota+1}}{n_\iota!}
 \int_0^\infty
 &e^{-\omega u}M_{j,\ell,r}(u)
 \int_0^u y^{n_\iota}
 e^{-(\zeta-\omega)y}\,\mathrm dy\mathrm du.
\end{aligned}
\]

To evaluate the inner integral, recall that,
for every nonnegative integer $n$ and
every complex number $a\neq0$,
\[
 \int_0^u y^n e^{-ay}\,\mathrm dy
 =
 \frac{n!}{a^{n+1}}
 \left[
 1-e^{-au}\sum_{v=0}^{n}\frac{(au)^v}{v!}
 \right].
\]
Indeed, the expression in brackets vanishes
at $u=0$, and its derivative is
$a^{n+1}u^n e^{-au}/n!$.
For real $a>0$, this is also the usual
Erlang distribution function identity;
the differentiation argument establishes
it for complex $a\neq0$ as well.

Applying this identity with
$a=\zeta-\omega$ and $n=n_\iota$, we obtain,
for $\omega\in\mathbb C_+\setminus\{\zeta\}$,
\[
\begin{aligned}
 T_{j,\ell,r}(\omega)
 =
 \sum_{\iota=1}^{K}p_\iota
 \left(\frac{\zeta}{\zeta-\omega}\right)^{n_\iota+1}
 \Biggl[
 &\int_0^\infty
 e^{-\omega u}M_{j,\ell,r}(u)\,\mathrm du-
 \sum_{v=0}^{n_\iota}
 \frac{(\zeta-\omega)^v}{v!}
 \int_0^\infty
 u^v e^{-\zeta u}M_{j,\ell,r}(u)\,\mathrm du
 \Biggr].
\end{aligned}
\]
The first integral is $H_{j,\ell,r}(\omega)$.
Moreover, Lemma~\ref{lem:mixed-transform-analytic}
gives
\begin{equation*}
 h_{j,\ell,r,v}
 =
 H_{j,\ell,r}^{(v)}(\zeta)
 =
 (-1)^v\int_0^\infty
 u^v e^{-\zeta u}M_{j,\ell,r}(u)\,\mathrm du.
\end{equation*}
Consequently,
\begin{align}
 T_{j,\ell,r}(\omega)
 =\sum_{\iota=1}^{K}p_\iota
 \left(\frac{\zeta}{\zeta-\omega}\right)^{n_\iota+1}
 \left[
 H_{j,\ell,r}(\omega)
 -
 \sum_{v=0}^{n_\iota}
 \frac{(-1)^v}{v!}
 (\zeta-\omega)^v h_{j,\ell,r,v}
 \right],
 \quad
 \omega\in\mathbb C_+\setminus\{\zeta\}.
 \label{eq:service-shift-transform}
\end{align}
The bracket is the remainder after subtracting
the Taylor polynomial of $H_{j,\ell,r}$
at $\zeta$ through order $n_\iota$.
It therefore vanishes to order at least
$n_\iota+1$ at $\zeta$, making the apparent
singularity removable.

This calculation applies at every idle period
moment order $r$: the Erlang structure is used
only to integrate over the service requirement,
while $M_{j,\ell,r}$ retains its full dependence
on the following idle period.
Define
\begin{equation*}
 \begin{aligned}
S(\omega)&\equiv\sum_{\iota=1}^{K}p_\iota\zeta^{n_\iota+1}
                  (\zeta-\omega)^{m-n_\iota-1},\\
 D(\omega)&\equiv (\zeta-\omega)^m-\gamma(\omega)S(\omega),
 \end{aligned}
\end{equation*}
and, for $0\leq v<m$,
\[
 b_v(\omega)\equiv\gamma(\omega)\frac{(-1)^v}{v!}
 \sum_{\substack{1\leq\iota\leq K\\n_\iota\geq v}}
 p_\iota\zeta^{n_\iota+1}
 (\zeta-\omega)^{m-n_\iota-1+v}.
\]
Substituting~\eqref{eq:service-shift-transform}
into~\eqref{eq:mixed-transformed-renewal} gives
\begin{equation}
 D(\omega)H_{j,\ell,r}(\omega)
 =(\zeta-\omega)^mR_{j,\ell,r}(\omega)
 -\sum_{v=0}^{m-1}b_v(\omega)h_{j,\ell,r,v},\quad\omega\in\mathbb{C}_+\setminus\{\zeta\}.
 \label{eq:main-kernel-identity}
\end{equation}
Since both sides are continuous at $\zeta$,
the identity holds there as well.
In fact, both sides are analytic throughout
$\mathbb C_+$, although continuity at $\zeta$
suffices for this extension.
The functions $D(\cdot)$ and $b_v(\cdot)$ depend only
on the interarrival time and service time
distributions and are independent of
$i,k,j,\ell,r$.
\begin{lemma}[Properties of the common kernel]
\label{lem:common-kernel}
The kernel $D(\cdot)$ is analytic in $\mathbb C_+$ and has exactly $m$ zeros
there, counted with multiplicity. If its distinct zeros are
$\xi_1,\ldots,\xi_s$, with multiplicities $q_1,\ldots,q_s$, then
\begin{equation*}
 \sum_{a=1}^{s}q_a=m.
\end{equation*}
Moreover, $\gamma(\xi_a)\ne0$ for every $a$.
\end{lemma}

Since $H_{j,\ell,r}(\cdot)$ is analytic, the product $(DH_{j,\ell,r})(\cdot)$ vanishes
to order at least $q_a$ at $\xi_a$. Differentiating \eqref{eq:main-kernel-identity}
yields 
\begin{equation}
 \sum_{v=0}^{m-1}
 b_v^{(n)}(\xi_a)h_{j,\ell,r,v}
 =
 \left.
 \frac{\mathrm d^n}{\mathrm d\omega^n}
 \left[
   (\zeta-\omega)^m R_{j,\ell,r}(\omega)
 \right]
 \right|_{\omega=\xi_a},
 \qquad
 1\leq a\leq s,\quad 0\leq n<q_a.
 \label{eq:main-linear-system}
\end{equation}
There are $m$ equations for $m$ unknowns. 

We write the linear system in matrix form.
The columns are indexed by $v=0,\ldots,m-1$,
and the rows by pairs $(a,n)$, where
$1\leq a\leq s$ identifies a kernel zero
$\xi_a$ and $0\leq n<q_a$ specifies
the derivative order.
Order the rows first by increasing $a$
and then by increasing $n$.
Since $\sum_{a=1}^{s}q_a=m$, the coefficient
matrix is $m\times m$, with entries
\[
 \mathsf M_{(a,n),v}
 \equiv b_v^{(n)}(\xi_a).
\]
Define the vector of unknown constants by
\[
 \mathbf h_{j,\ell,r}
 \equiv
 (h_{j,\ell,r,0},\ldots,h_{j,\ell,r,m-1})^{\mathsf T},
\]
and the right-hand side vector, using the
same row ordering, by \[
 (\mathbf f_{j,\ell,r})_{(a,n)}
 \equiv
 \left.
 \frac{\mathrm d^n}{\mathrm d\omega^n}
 \left[
   (\zeta-\omega)^m R_{j,\ell,r}(\omega)
 \right]
 \right|_{\omega=\xi_a}.
\]
Then \eqref{eq:main-linear-system} becomes
\begin{equation}
 \mathsf M\mathbf h_{j,\ell,r}
 =
 \mathbf f_{j,\ell,r}.
 \label{eq:matrix-linear-system}
\end{equation}
A key feature is that the coefficient matrix
$\mathsf M$ is independent of all workload
powers and moment orders $i,k,j,\ell,r$:
it depends only on the interarrival time
and service time distributions.
Thus the same matrix factorization can
be reused throughout the recursion;
only the right-hand side vector changes.
\begin{lemma}[Nonsingularity of the coefficient matrix]
\label{lem:coefficient-matrix-non-singular}
The matrix $\mathsf M$ is nonsingular. Thus
\eqref{eq:matrix-linear-system} has a unique solution for every
right-hand side.
\end{lemma}

\subsection{Recursive computation of transforms and joint moments}

For each $r\geq1$, the recursion starts
at $(j,\ell)=(0,0)$, for which
\[
    R_{0,0,r}(\omega)=E_r(\omega).
\]
The function $E_r$ is determined by the
interarrival time distribution through
the recurrence in
Lemma~\ref{lem:terminal-transform}.
Thus the right-hand side of the initial
linear system is known.

Solving~\eqref{eq:main-linear-system} gives the constants for the pure
idle moment and hence $H_{0,0,r}$ and $T_{0,0,r}$.
At workload-functional order one, the forcing terms are consequently
\begin{align*}
 R_{1,0,r}(\omega)
 &=\frac{(-1)^{i+1}}{i+1}E_r^{(i+1)}(\omega)
 +\sum_{u,v\geq0}c_{u,v}^{1,0}\Gamma_v(\omega)(-1)^u
 T_{0,0,r}^{(u)}(\omega),\\
 R_{0,1,r}(\omega)
 &=\frac{(-1)^{k+1}}{k+1}E_r^{(k+1)}(\omega)
 +\sum_{u,v\geq0}c_{u,v}^{0,1}\Gamma_v(\omega)(-1)^u
 T_{0,0,r}^{(u)}(\omega).
\end{align*}
For $r=0$, the base is known:
\[
 H_{0,0,0}(\omega)=T_{0,0,0}(\omega)=\frac1\omega,
 \qquad h_{0,0,0,v}=\frac{(-1)^v v!}{\zeta^{v+1}}.
\]
The reduced workload-only forcing then gives the familiar initialization
\[
 R_{1,0,0}(\omega)=\frac{i![1-\gamma(\omega)]}{\omega^{i+2}},
 \qquad
 R_{0,1,0}(\omega)=\frac{k![1-\gamma(\omega)]}{\omega^{k+2}}.
\]

More generally, once all required transforms with smaller $p+q$ at
the same idle order $r$ are known, \eqref{eq:explicit-R} determines
$R_{j,\ell,r}$. Solve~\eqref{eq:main-linear-system} for the constants.
The matrix is shared by all values of $i,k,j,\ell,r$, so one matrix
factorization can be reused throughout the computation for a fixed
queueing model.

Conditioning on the independent initial service requirement gives
\begin{align}
 \mathbb EZ_i^jZ_k^\ell I^r
 &=\int_0^\infty M_{j,\ell,r}(x)f_B(x)\,\mathrm dx=\sum_{\iota=1}^{K}p_\iota\frac{\zeta^{n_\iota+1}}{n_\iota!}
 \int_0^\infty x^{n_\iota}e^{-\zeta x}M_{j,\ell,r}(x)\,\mathrm dx
\nonumber  \\&=\sum_{\iota=1}^{K}
 p_\iota\frac{\zeta^{n_\iota+1}(-1)^{n_\iota}}{n_\iota!}
 h_{j,\ell,r,n_\iota}.
 \label{eq:unconditional-joint-moments}
\end{align}
This proves~\eqref{eq:main-joint-moments} without Laplace inversion.

To continue to higher orders, define
\[
 N_{j,\ell,r}(\omega)\equiv(\zeta-\omega)^mR_{j,\ell,r}(\omega)
 -\sum_{v=0}^{m-1}b_v(\omega)h_{j,\ell,r,v}.
\]
The kernel identity gives
\[
 H_{j,\ell,r}(\omega)=\frac{N_{j,\ell,r}(\omega)}{D(\omega)},
 \qquad D(\omega)\ne0.
\]
The linear system ensures that the numerator vanishes to at least
the multiplicity of each kernel zero. The quotient therefore extends
analytically to those zeros, with
\[
 H_{j,\ell,r}(\xi_a)
 =\frac{N_{j,\ell,r}^{(q_a)}(\xi_a)}{D^{(q_a)}(\xi_a)}.
\]
Thus, once the linear system has been solved,
the constants
$h_{j,\ell,r,0},\ldots,h_{j,\ell,r,m-1}$
are known.
Together with the previously computed
forcing term $R_{j,\ell,r}$, they determine
$H_{j,\ell,r}$ throughout $\mathbb C_+$
through \eqref{eq:main-kernel-identity},
with removable extensions at the kernel zeros.
Equation~\eqref{eq:service-shift-transform}
then determines $T_{j,\ell,r}$ and its
derivatives needed at subsequent
workload-functional moment orders.

\subsection{Overview of the recursive method}

For each fixed idle period moment order $r$,
the recursion proceeds in increasing
workload-functional order $j+\ell$.
When $r>0$, it starts with the pure idle
moment $M_{0,0,r}(x)=\mathbb EI^r(x)$.
Its forcing transform is $R_{0,0,r}=E_r$,
which is computed using the recurrence in
Lemma~\ref{lem:terminal-transform}.
The procedure below then determines
$H_{0,0,r}$ and $T_{0,0,r}$.
When $r=0$, the starting transforms are
already known:
$H_{0,0,0}(\omega)=T_{0,0,0}(\omega)=1/\omega$.

At each subsequent workload-functional
order, the method consists of four steps.
First, conditioning on the first arrival
gives the renewal-type equation
\eqref{eq:mixed-renewal}.
Its terminal contribution accounts for
the idle duration $C-x$ when $C\geq x$. Second, \eqref{eq:explicit-R} determines
the forcing transform $R_{j,\ell,r}$
from $E_r$ and the previously computed
transforms $T_{p,q,r}$ with $p+q<j+\ell$,
together with their required derivatives. Third, the service-shift relation
\eqref{eq:service-shift-transform} yields
the common kernel identity
\eqref{eq:main-kernel-identity}.
Analyticity at the kernel zeros imposes
the cancellation conditions forming
the nonsingular linear system
\eqref{eq:main-linear-system}.
Its solution gives the constants
$h_{j,\ell,r,0},\ldots,h_{j,\ell,r,m-1}$.
The coefficient matrix is common to all
workload powers and moment orders,
including $r$.

Finally, these constants yield
$\mathbb EZ_i^jZ_k^\ell I^r$ directly
through \eqref{eq:unconditional-joint-moments},
without Laplace-transform inversion.
Together with $R_{j,\ell,r}$, they also
determine $H_{j,\ell,r}$ and hence
$T_{j,\ell,r}$.
Their values and derivatives at the kernel
zeros provide the inputs needed at
higher workload-functional orders.
\section{Illustration: the $G/M/1$ queue}
\label{sec:GM1}

We illustrate the recursion for exponential service times with rate
$\zeta>0$, assuming $1/\zeta<\mathbb EC<\infty$.
For each idle period moment order $r$ considered, assume also that
$\mathbb EC^r<\infty$, a condition that is automatic when $r=0$.
Here $m=1$, so the linear system reduces to a scalar equation.

\subsection{The scalar recursion}

The common kernel is
\[
 D(\omega)=\zeta-\omega-\zeta\gamma(\omega).
\]
By Lemma~\ref{lem:common-kernel}, it has a unique zero $\xi$ in
$\mathbb C_+$, counted with multiplicity.
Since $D'(0+)=\zeta\mathbb EC-1>0$ and $D(\zeta)<0$, this zero
is real, simple, and belongs to $(0,\zeta)$. It satisfies
\begin{equation*}
 \zeta-\xi=\zeta\gamma(\xi).
 \end{equation*}
For numerical computation, one may apply bisection to
$\Phi(t)=(1-\gamma(t))/t-1/\zeta$, extended continuously at zero
by $\Phi(0)=\mathbb EC-1/\zeta$.
Indeed, $\Phi$ is strictly decreasing, with $\Phi(0)>0$ and
$\Phi(\zeta)<0$; its integral representation is
$\Phi(t)=\int_0^\infty e^{-tu}\mathbb P(C>u)\,\mathrm du-1/\zeta$.
The root is computed once and reused at every moment order.

At order $(j,\ell,r)$, the kernel identity reads
\[
 D(\omega)H_{j,\ell,r}(\omega)
 = (\zeta-\omega)R_{j,\ell,r}(\omega)
 -\zeta\gamma(\omega)h_{j,\ell,r,0}.
\]
Cancellation at $\xi$ gives
\begin{equation}
 h_{j,\ell,r,0}=R_{j,\ell,r}(\xi),
 \qquad
 \mathbb EZ_i^jZ_k^\ell I^r=\zeta R_{j,\ell,r}(\xi).
 \label{eq:GM1-joint-moments}
\end{equation}
The transforms required at subsequent orders are then
\begin{align}
 H_{j,\ell,r}(\omega)
 &=\frac{(\zeta-\omega)R_{j,\ell,r}(\omega)
 -\zeta\gamma(\omega)R_{j,\ell,r}(\xi)}{D(\omega)},
 \label{eq:GM1-transform}\\
 T_{j,\ell,r}(\omega)
 &=\zeta\frac{R_{j,\ell,r}(\omega)-R_{j,\ell,r}(\xi)}{D(\omega)},
 \label{eq:GM1-service-shift}
\end{align}
with removable values at $\xi$.
In particular, suppressing the indices temporarily,
\begin{equation}
 T(\xi)=\frac{\zeta R'(\xi)}{D'(\xi)},
 \qquad
 T'(\xi)=\frac{\zeta R''(\xi)-D''(\xi)T(\xi)}{2D'(\xi)}.
 \label{eq:GM1-removable-values}
\end{equation}
Higher derivatives follow by repeated differentiation of
$DT=\zeta[R-R(\xi)]$.

For each fixed $r$, the recursion proceeds
in increasing workload-functional order
$j+\ell$.
When $r=0$, the initial transforms are
$H_{0,0,0}(\omega)=T_{0,0,0}(\omega)=1/\omega$.
When $r>0$, we first compute
$R_{0,0,r}=E_r$ using
Lemma~\ref{lem:terminal-transform};
equations~\eqref{eq:GM1-transform}
and~\eqref{eq:GM1-service-shift}
then determine $H_{0,0,r}$ and $T_{0,0,r}$.
At each subsequent order, \eqref{eq:explicit-R}
determines $R_{j,\ell,r}$ from the transforms
already computed at smaller orders $p+q<j+\ell$.
Equation~\eqref{eq:GM1-joint-moments} gives
the target moment, while
\eqref{eq:GM1-transform}
and~\eqref{eq:GM1-service-shift}
provide the transforms needed to continue.
Thus any prescribed finite collection
of joint moments can be obtained through
finitely many algebraic operations,
differentiations, and evaluations,
without Laplace-transform inversion.

\subsection{Recovery of classical workload and idle period moments}

For the first moment of $Z_a$,
Formula~\eqref{eq:explicit-R}, with $r=0$
and $T_{0,0,0}(\omega)=1/\omega$, gives
\begin{equation}
    R_a(\omega)
    =
    \frac{a![1-\gamma(\omega)]}{\omega^{a+2}},
    \qquad
    \mathbb EZ_a
    =
    \zeta R_a(\xi)
    =
    \frac{a!}{\xi^{a+1}},
    \qquad a\geq0.
    \label{eq:GM1-first-moments}
\end{equation}
This recovers a classical $G/M/1$ identity.
Indeed, the stationary workload conditional
on being positive is exponential with rate
$\xi$, and $\mathbb E\tau=1/\xi$;
see Adan, Boxma and
Perry~\cite[Sections~2-4]{AdanBoxmaPerry2005}
and, for the mean busy period length,
Cohen~\cite[p.~227]{Cohen1982}.
The regenerative identity from the
introduction therefore gives
$\mathbb EZ_a=\mathbb E\tau\,
\mathbb E[W_\infty^a\mid W_\infty>0]
=a!/\xi^{a+1}$.
In particular, for the busy period area
$A=Z_1$, we recover $\mathbb EA=1/\xi^2$.

For the pure idle period moments,
$R_{0,0,r}=E_r$ and
\eqref{eq:GM1-joint-moments} yield
\[
    \mathbb EI^r=\zeta E_r(\xi),
    \qquad r\geq1,
\]
whenever $\mathbb EC^r<\infty$.
These moments are also determined by
the classical idle period transform;
see Adan, Boxma and
Perry~\cite[Theorem~1]{AdanBoxmaPerry2005}.
In our notation, their formula reads
\[
    \mathbb Ee^{-sI}
    =
    \frac{\xi-\zeta[1-\gamma(s)]}{\xi-s},
    \qquad s\geq0,
\]
with the removable singularity at $s=\xi$.
Thus the recursion recovers both the
classical first workload-functional moments
and the moments of the following idle period.
\subsection{The second area moment and complete-cycle calculations}

We give one higher-order calculation to illustrate the recursion. Let $R_A(\omega)=[1-\gamma(\omega)]/\omega^3$ and write
$T_A$ for the corresponding service-shift transform.
Since $g_1(z+t,t)=zt+t^2/2$, expanding
\eqref{eq:explicit-R} with $T_{0,0,0}(\omega)=1/\omega$ gives
\begin{equation*}
\begin{aligned}
 R_{A^2}(\omega)={}&
 \frac{6[1-\gamma(\omega)]}{\omega^5}
 +\frac{6\gamma'(\omega)}{\omega^4}
 -\frac{\gamma''(\omega)}{\omega^3}+2\gamma'(\omega)T_A'(\omega)
 +\gamma''(\omega)T_A(\omega).
\end{aligned}
\end{equation*}
Here $T_A(\xi)$ and $T_A'(\xi)$ are obtained from
\eqref{eq:GM1-removable-values} using the known function $R_A$.
Set $\Delta=1+\zeta\gamma'(\xi)=-D'(\xi)>0$.
Substitution and simplification yield
\begin{equation*}
 \mathbb EA^2
 =\zeta R_{A^2}(\xi)
 =\frac{6}{\Delta\xi^4}
  +\frac{2\zeta\gamma''(\xi)}{\Delta^2\xi^3}.
\end{equation*}
The same scalar procedure gives
\begin{equation*}
 \mathbb E\tau^2=\frac{2}{\Delta\xi^2},
 \qquad
 \mathbb E\tau A
 =\frac{3}{\Delta\xi^3}
  +\frac{\zeta\gamma''(\xi)}{2\Delta^2\xi^2}.
\end{equation*}
These workload-only moments require no additional
interarrival time moment assumptions.

The extension with $I$ fits the same calculation.
Starting from $R_{0,0,r}=E_r$ gives, for $r\geq1$,
\begin{align*}
 \mathbb E\tau I^r
 &=-\frac{\zeta E_r'(\xi)}{\Delta},
\\
 \mathbb EAI^r
 &=\frac{\zeta}{2\Delta^2}
 \left[\Delta E_r''(\xi)
       -\zeta\gamma''(\xi)E_r'(\xi)\right].
\end{align*}
Recalling the definition of $\Gamma_v$
in~\eqref{eq: GAMMA}, these identities
follow by applying
\eqref{eq:GM1-removable-values} to
$T_{0,0,r}$ in the forcing terms
\[
    R_{\tau;r}
    =
    -E_r'+\Gamma_1T_{0,0,r},
    \qquad
    R_{A;r}
    =
    \frac{E_r''}{2}
    -\Gamma_1T_{0,0,r}'
    +\frac{\Gamma_2T_{0,0,r}}{2}.
\]
Thus, when $\mathbb EC^2<\infty$,
taking $r=1$ in these identities and
using $\mathbb EI^r=\zeta E_r(\xi)$
for $r=1,2$ yields the remaining moments
$\mathbb E\tau I$, $\mathbb EAI$,
$\mathbb EI$ and $\mathbb EI^2$.
\begin{remark}
    \normalfont The moments $\mathbb E\tau I^r$ can also
be obtained by differentiating the joint
busy period and idle period transform in Adan,
Boxma and Perry~\cite[Section~7, Theorem~3
and Remark~9]{AdanBoxmaPerry2005}.
Our recursion additionally yields the
area-idle period moments $\mathbb EAI^r$,
which are not determined by that
bivariate transform.
\end{remark}

Together with the workload-only moments above,
these quantities determine the regenerative
variance constant $v_W$ defined in
\eqref{eq: variance}.
Writing
$\bar w=\mathbb EA/(\mathbb E\tau+\mathbb EI)$,
we obtain
\[
\begin{aligned}
 v_W
 =
 \frac{1}{\mathbb E\tau+\mathbb EI}
 \Bigl[
 &\mathbb EA^2
 -2\bar w\bigl(
   \mathbb EA\tau+\mathbb EAI
 \bigr)+\bar w^2\bigl(
   \mathbb E\tau^2
   +2\mathbb E\tau I
   +\mathbb EI^2
 \bigr)
 \Bigr].
\end{aligned}
\]
Every moment in this expression is given
by the formulas above, so $v_W$ can be
evaluated whenever $\mathbb EC^2<\infty$.

For exponential interarrivals with rate
$\lambda<\zeta$, our expression reduces to
\[
    \mathbb EA^2
    =
    \frac{2(3\zeta+2\lambda)}
         {(\zeta-\lambda)^5}.
\]
This agrees with
Cohen's~\cite[Eq.~(3.9)]{Cohen1978}
formula for the second moment of the
busy-period workload area in the $M/G/1$
queue, specialized to exponential
service times. In addition, for Poisson arrivals, the strong Markov
property implies that the following idle
period is exponential with rate $\lambda$
and independent of the preceding
busy period functionals.
Since $E_r=(r!/\lambda^r)E_0$, the scalar
recursion also recovers the factorization
\[
    \mathbb EZ_i^jZ_k^\ell I^r
    =
    \frac{r!}{\lambda^r}
    \mathbb EZ_i^jZ_k^\ell.
\]

\section{Proofs of Section~\ref{sec:approximation}}
\label{sec: proof approximation}

\subsection{Proof of Proposition~\ref{prop: approximation}}

Fix $L\geq2$ and write $X=B^{[L,n]}$, $Y=\widehat B^{[L]}$,
and $K=\lceil nY\rceil$.
The conditional Erlang mean and variance give
\[
\begin{aligned}
 \mathbb E(X-Y)^2
 &=\mathbb E[\operatorname{Var}(X\mid Y)]
   +\mathbb E\bigl(\mathbb E[X\mid Y]-Y\bigr)^2\\
 &=\mathbb E\frac K{n^2}
   +\mathbb E\left(\frac Kn-Y\right)^2
 \leq\frac Ln+\frac1{n^2}\longrightarrow0,
\end{aligned}
\]
since $K\leq nL$ and $0\leq K/n-Y<1/n$.
The remaining assertions follow from convergence in $\mathbb L^2$. \hfill$\blacksquare$

\subsection{Proof of Theorem~\ref{thm:general-service-approximation}}

Fix $i,k,j,\ell,r$ as in the theorem, and recall $d=(i+1)j+(k+1)\ell$. The first two steps provide uniform busy period moment bounds at
fixed $L$. The third establishes convergence of the joint moments
at this level, and the fourth removes the truncation.

\medskip\noindent
\textit{Step 1: service time convergence and exponential moments.}
Fix $L\geq2$ and abbreviate $\widehat B=\widehat B^{[L]}$,
$B_n=B^{[L,n]}$, and $K_n=\lceil n\widehat B\rceil$.
Proposition~\ref{prop: approximation} gives $B_n\Rightarrow\widehat B$
and $\mathbb EB_n\to\mathbb E\widehat B<\mathbb EC$;
the approximating queues are stable for all sufficiently large $n$.
For $t>0$ and $n\geq2t$,
\[
 \mathbb E[e^{tB_n}\mid\widehat B]
 =(1-t/n)^{-K_n}
 \leq e^{2tK_n/n}\leq e^{2tL},
\]
using $-\log(1-u)\leq2u$ for $0\leq u\leq1/2$ and $\hat{B} \leq L$. Since $K_n/n\to\widehat B$ and $-n\log(1-t/n)\to t$ as $n\to\infty$,
dominated convergence gives
\begin{equation*}
 M_n(t)\equiv\mathbb Ee^{tB_n}
 \xrightarrow{n\to\infty}\widehat M(t)\equiv\mathbb Ee^{t\widehat B},
 \qquad M_n(t)\leq e^{2tL},\quad n\geq2t.
\end{equation*}

\medskip\noindent
\textit{Step 2: uniform busy period and customer-count moments.}
Write $\gamma(t)=\mathbb Ee^{-tC}$ and $\widehat M(t)\equiv\mathbb Ee^{\widehat B t}$ for every $t>0$.
Since $(\widehat M\gamma)'(0+)=\mathbb E\widehat B-\mathbb EC<0$,
choose $\theta>0$, $\overline\rho<1$, and $n_0\geq2\theta$ such that
$M_n(\theta)\gamma(\theta)\leq\overline\rho$ for all $n\geq n_0$.
Choose $0<\eta\leq\theta/2$ with
$\kappa=(\overline\rho e^{4\eta L})^{1/2}<1$.
These choices may depend on $L$, but are independent of $n$.

Let $\tau_n(x)$ denote the duration of the
initial busy period in the queue with
service time distribution equal to the
law of $B_n$, starting at an arrival epoch
with deterministic workload $x>0$.
Let $Q_{n,x}$ count the arrivals strictly
between time $0$ and $\tau_n(x)$.
The arrival at time $0$ is not counted,
and an arrival coinciding with workload
exhaustion belongs to the next busy period. On $\{Q_{n,x}\geq q\}$, the workload
immediately before the $q$th arrival is
strictly positive, so
\[
    x+\sum_{v=1}^{q-1}B_{n,v}
      -\sum_{v=1}^{q}C_v>0.
\]
Adding $B_{n,q}>0$ gives
\[
    \{Q_{n,x}\geq q\}
    \subseteq
    \left\{
      x+\sum_{v=1}^{q}(B_{n,v}-C_v)>0
    \right\}.
\]
Thus, for every $n\geq n_0$, $x>0$ and integer
$q\geq1$, the exponential Markov inequality
and independence give 
\[
\begin{aligned}
 \mathbb P(Q_{n,x}\geq q)
 &\leq
 \mathbb P\left(
     x+\sum_{v=1}^{q}(B_{n,v}-C_v)>0
 \right)\\
 &\leq
 e^{\theta x}
 \mathbb E\exp\left(
     \theta\sum_{v=1}^{q}(B_{n,v}-C_v)
 \right)\\
 &=e^{\theta x}
   [M_n(\theta)\gamma(\theta)]^q\\
 &\leq e^{\theta x}\overline\rho^{\,q},
 \qquad n\geq n_0,\quad q\geq1.
\end{aligned}
\]
For the same range of $n,x,q$,
Cauchy-Schwarz and
$M_n(2\eta)\leq e^{4\eta L}$ yield,
\[
 \mathbb Ee^{\eta\sum_{v=1}^{q}B_{n,v}}
                  \mathbf1_{\{Q_{n,x}=q\}}
 \leq M_n^{q/2}(2\eta)\sqrt{\mathbb P(Q_{n,x}= q)}\leq M_n^{q/2}(2\eta)\sqrt{\mathbb P(Q_{n,x}\geq q)}
 \leq e^{\theta x/2}\kappa^q.
\]
Workload conservation and summation over $q\geq0$ therefore yield
\begin{equation*}
 \mathbb Ee^{\eta\tau_n(x)}
 \leq e^{\eta x}\left(1+e^{\theta x/2}
                  \sum_{q=1}^{\infty}\kappa^q\right)
 \leq\frac{e^{(\eta+\theta/2)x}}{1-\kappa}.
\end{equation*}
Write $\tau_n=\tau^{[L,n]}$ for the busy period initiated by an
independent $B_n$. Averaging the preceding estimate gives
\[
 \sup_{n\geq n_0}\mathbb Ee^{\eta\tau_n}
 \leq\frac{\sup_{n\geq n_0}M_n(\eta+\theta/2)}{1-\kappa}
 \leq\frac{e^{2\theta L}}{1-\kappa}<\infty.
\]
The bounded limiting model satisfies the same type of estimate.

We next bound the moments of the number
of customers served during a busy period
in terms of the moments of its duration.
Together with the exponential-moment
bounds established above, these estimates
will control $\mathbb EN\tau^d$,
which arises in the domination argument
for joint moments involving the following
idle period.
The constants in these customer-count
moment bounds depend only on the
interarrival time distribution and the
moment order, so the same bounds apply
to both the approximating queues and
the target queue.

Fix $s>0$. Since $C>0$ almost surely,
$0<\gamma(s)<1$.
We may therefore choose
$0<c<-\log\gamma(s)/s$, ensuring that
$b\equiv e^{sc}\gamma(s)<1$. Let $N$ denote the number of customers
served during the busy period, and let
$T_q=\sum_{v=1}^{q}C_v$ denote the time
of the $q$th arrival after time zero.
Since $N>q$ implies $T_q<\tau$, for
every integer $q\geq1$,
\[
    \{N>q\}
    \subseteq
    \{\tau>cq\}\cup\{T_q<cq\}.
\]
Indeed, if $\tau\leq cq$ and $T_q<\tau$,
then $T_q<cq$.
By the exponential Markov inequality
and independence of the interarrival times,
\[
\begin{aligned}
    \mathbb P(T_q<cq)
    &\leq e^{scq}\mathbb Ee^{-sT_q}=\bigl[e^{sc}\gamma(s)\bigr]^q
    =b^q.
\end{aligned}
\]
Consequently,
\[
    \mathbb P(N>q)
    \leq\mathbb P(\tau>cq)+b^q.
\]

For $p\geq1$, the tail-sum identity gives
\[
\begin{aligned}
    \mathbb EN^p
    &=
    \sum_{q=0}^{\infty}
    \bigl[(q+1)^p-q^p\bigr]\mathbb P(N>q)\\
    &\leq
    \mathbb E\left\lceil\frac{\tau}{c}\right\rceil^p
    +
    \sum_{q=0}^{\infty}
    \bigl[(q+1)^p-q^p\bigr]b^q\\
    &\leq
    2^{p-1}\left(1+c^{-p}\mathbb E\tau^p\right)
    +
    \sum_{q=0}^{\infty}
    \bigl[(q+1)^p-q^p\bigr]b^q\\
    &\leq K_p(1+\mathbb E\tau^p).
\end{aligned}
\]
Here we used
$\lceil\tau/c\rceil\leq1+\tau/c$.
The series is finite because $b<1$,
so $K_p$ can be chosen to depend only
on the interarrival time distribution
and $p$. Consequently, $\tau_n$ and the corresponding counts $N_n$ have
uniformly bounded polynomial moments at fixed $L$.

\medskip\noindent
\textit{Step 3: convergence of the joint moments for fixed $L$.}
By Proposition~\ref{prop: approximation},
$B_n\Rightarrow\widehat B$.
Using inverse distribution functions
with common i.i.d.\ uniforms, we couple
the service sequences so that
$B_{n,v}\to\widehat B_v$ almost surely
for every $v\geq0$.
We use the same independent interarrival
sequence in all models. Let $\widehat N$ denote the number of
customers served during the bounded-model
busy period, and define
\[
    \widehat S_q
    \equiv
    \sum_{v=0}^{q-1}\widehat B_v-T_q.
\]
The atomless service law and its independence
of the interarrival sequence imply that,
almost surely, $\widehat S_q\neq0$ for every
$q\geq1$.
By the definition of $\widehat N$, it follows
that
\[
    \widehat S_q>0
    \quad\text{for }1\leq q<\widehat N,
    \qquad
    \widehat S_{\widehat N}<0.
\]
Thus the workload remains positive until
each arrival within the busy period and
is exhausted strictly before the next
arrival after the last customer.
Under the coupling, $S_{n,q}\to\widehat S_q$
almost surely for every $q$.
Since $\widehat N<\infty$ almost surely
and $\widehat S_q\neq0$ for
$1\leq q\leq\widehat N$, there exists an
almost surely finite random index $n_*$
such that, for every $n\geq n_*$,
\[
    S_{n,q}>0
    \quad\text{for }1\leq q<\widehat N,
    \qquad
    S_{n,\widehat N}<0.
\]
Consequently, $N_n=\widehat N$ for every
$n\geq n_*$, almost surely.
Continuity of the contributions from the finitely many workload
segments then gives $Z_a^{[L,n]}\to\widehat Z_a^{[L]}$ and
$\tau_n\to\widehat\tau$ almost surely.
For the following idle periods,
\[
 I_n\equiv I^{[L,n]}=T_{\widehat N}-\tau_n
 \longrightarrow T_{\widehat N}-\widehat\tau
 =\widehat I^{[L]}
\]
for all sufficiently large $n$.

Set $P_n\equiv(Z_i^{[L,n]})^j(Z_k^{[L,n]})^\ell$.
Let $W_n$ denote the workload process
in the approximating model.
Since $W_n(t)\leq\tau_n-t$ for
$0\leq t<\tau_n$, we have
$0\leq P_n\leq\tau_n^d$.
In addition, denote $Y_n\equiv P_nI_n^r$ and
$Y_{n,u}\equiv P_n(I_n\wedge u)^r$ for $u>0$.
For fixed $u$, the bound $Y_{n,u}\leq u^r\tau_n^d$ gives uniform
integrability, and hence convergence of the truncated expectations.
To control the remaining tails, let
$V_{n,h}=\sum_{v=0}^{h-1}B_{n,v}$.
On $\{N_n=h\}$, $\tau_n=V_{n,h}$ and $I_n\leq C_h$.
Moreover, $\{N_n\geq h\}$ and $V_{n,h}$ are independent of $C_h$.
Consequently,
\[
\begin{aligned}
 0\leq\mathbb E(Y_n-Y_{n,u})
 &\leq\mathbb E\sum_{h=1}^{N_n}
       V_{n,h}^d C_h^r\mathbf1_{\{C_h>u\}}\leq\mathbb EC^r\mathbf1_{\{C>u\}}
       \mathbb EN_n\tau_n^d.
\end{aligned}
\]
The last expectations are uniformly bounded by Step~2 and
Cauchy-Schwarz. The same estimate holds in the limiting bounded model.
Since $\mathbb EC^r<\infty$, first letting $n\to\infty$ and then
$u\to\infty$ proves convergence of the joint moments at fixed $L$.
No interarrival time moment above order $r$ is used.

\medskip\noindent
\textit{Step 4: removal of the truncation.}
Couple the bounded and target services by
$\widehat B_v^{[L]}=(B_v\wedge L)(1-U_v/L)\uparrow B_v$ as $L\uparrow\infty$,
using common independent interarrivals.
Let $N$ be the target busy period customer count and
$S_q=\sum_{v=0}^{q-1}B_v-T_q$.
For $q<N$, the finitely many strict inequalities $S_q>0$ are
preserved for all sufficiently large $L$.
At $q=N$, the bounded-model comparison is at most $S_N\leq0$
for every $L$.
Thus $\widehat N^{[L]}=N$ for every sufficiently large $L$,
even when $S_N=0$.
Convergence of the finitely many workload segments gives
$\widehat Z_a^{[L]}\to Z_a$ and $\widehat\tau^{[L]}\to\tau$;
also $\widehat I^{[L]}=T_N-\widehat\tau^{[L]}\to I$ eventually.
All these convergences are almost sure.

For $r=0$, service monotonicity gives
$\widehat Z_a^{[L]}\uparrow Z_a$.
Monotone convergence proves the outer moment limit, allowing an
infinite target moment.

For $r\geq1$, let $V_h=\sum_{v=0}^{h-1}B_v$ and define
\[
 K\equiv\sum_{h=1}^{N}V_h^d C_h^r.
\]
Since $\widehat N^{[L]}\leq N$ and,
for every integer $h\geq1$,
\[
    \sum_{v=0}^{h-1}\widehat B_v^{[L]}
    \leq V_h,
    \qquad
    \widehat I^{[L]}\leq C_h
    \quad\text{on }\{\widehat N^{[L]}=h\},
\]
we obtain
\[
    (\widehat Z_i^{[L]})^j
    (\widehat Z_k^{[L]})^\ell
    (\widehat I^{[L]})^r
    \leq K,
    \qquad L\geq2.
\]
The factor $C_h^r$ in $K$ bounds the
idle period contribution, since the idle
period is the remaining part of the
terminal interarrival interval.
The bound is uniform in $L$, as $K$
depends only on the target-model variables
and the common interarrival times.
Independence of $C_h$ from the preceding comparisons and services gives
\[
 \mathbb EK
 =\mathbb EC^r\,\mathbb E\sum_{h=1}^{N}V_h^d
 \leq\mathbb EC^r\,\mathbb EN\tau^d<\infty.
\]
Indeed, $\mathbb EB^{d+1}<\infty$ implies
$\mathbb E\tau^{d+1}<\infty$ by the
classical busy period moment criterion;
see Foss and
Sapozhnikov~\cite[Example~1]{FossSapozhnikov2004}. The count bound in Step~2 and H\"older's inequality then
give $\mathbb EN\tau^d<\infty$ (for $d=0$, use $\mathbb EN<\infty$).
Dominated convergence proves the outer moment limit and finiteness
of the target joint moment.
Combining Steps~3 and~4 proves the theorem. 
\hfill$\blacksquare$

\subsection{Proof of Proposition~\ref{cor:general-service-moment-criterion}}

We first consider $r=0$.
Since subsequent arrivals can only postpone
exhaustion, $W(t)\leq\tau-t$ for $0\leq t<\tau$.
Also, $W(t)\geq B_0-t$ for $0\leq t<B_0$.
Integrating gives
\[
    \frac{B_0^{a+1}}{a+1}
    \leq Z_a
    \leq
    \frac{\tau^{a+1}}{a+1},
    \qquad a\geq0.
\]
Thus, with $\chi=(i+1)^j(k+1)^\ell$,
\[
    B_0^d
    \leq \chi Z_i^jZ_k^\ell
    \leq \tau^d.
\]
The first inequality proves necessity of
$\mathbb EB^d<\infty$.
Conversely, $\mathbb EB^d<\infty$
implies $\mathbb E\tau^d<\infty$
by the classical busy-period moment
criterion; see Foss and
Sapozhnikov~\cite[Example~1]{FossSapozhnikov2004}.
The upper bound then yields
$\mathbb EZ_i^jZ_k^\ell<\infty$.

Now let $r\geq1$, and assume
$\mathbb EB^{d+1}<\infty$ and
$\mathbb EC^r<\infty$.
The terminal-interarrival argument in
Step~4 of the preceding proof gives
\[
    \mathbb EZ_i^jZ_k^\ell I^r
    \leq
    \frac{\mathbb EC^r}{\chi}
    \mathbb EN\tau^d.
\]
The busy period moment criterion yields
$\mathbb E\tau^{d+1}<\infty$; see
Foss and Sapozhnikov~\cite[Example~1]{FossSapozhnikov2004}.
The customer-count bound then gives
$\mathbb EN^{d+1}<\infty$.
For $d\geq1$, H\"older's inequality implies
\[
    \mathbb EN\tau^d
    \leq
    (\mathbb EN^{d+1})^{1/(d+1)}
    (\mathbb E\tau^{d+1})^{d/(d+1)}
    <\infty.
\]
For $d=0$, use $\mathbb EN<\infty$.
This proves the stated sufficient conditions
for moments involving the following idle period. \hfill$\blacksquare$

\section{Proofs of Section~\ref{sec:main-result}}\label{sec: ME proof}

\subsection{Proof of Lemma~\ref{lem:finite-mixed-transform}}

Fix nonnegative integers $i,k,j,\ell,r$
and recall that
$\mu_r=\mathbb EC^r<\infty$.
For $r=0$, this condition is automatic,
with $\mu_0=1$.
In addition, remember that $d=(i+1)j+(k+1)\ell$. We first bound the busy period duration
and its customer count, and then include
the following idle period.

The service time moment generating
function is
\[
    M_B(t)
    =
    \mathbb Ee^{tB}
    =
    \sum_{\iota=1}^{K}
    p_\iota
    \left(\frac{\zeta}{\zeta-t}\right)^{n_\iota+1},
    \qquad 0\leq t<\zeta.
\]
Set $\rho(t)\equiv M_B(t)\gamma(t)$.
Since
\[
    \rho(0)=1,
    \qquad
    \rho'(0+)=\mathbb EB-\mathbb EC<0,
\]
we have $\rho(\theta)<1$ for every
sufficiently small $\theta>0$.

Let $Q_x$ count the arrivals strictly
between time $0$ and $\tau(x)$, and let
$N_x=Q_x+1$ be the total number of
customers served during this busy period.
On $\{Q_x\geq q\}$, the workload immediately
before the $q$th subsequent arrival is
strictly positive.
Adding its positive service requirement
and applying the exponential Markov
inequality gives
\begin{equation}
\begin{aligned}
    \mathbb P(Q_x\geq q)
    &\leq
    \mathbb P\left(
       x+\sum_{v=1}^{q}(B_v-C_v)>0
    \right)\leq
    e^{\theta x}\rho^q(\theta),
    \qquad q\geq1,\quad 0<\theta<\zeta.
\end{aligned}
\label{eq: exponential bound}
\end{equation}
Thus, choosing $\theta$ such that $\rho(\theta)<1$
and summing the tail bound gives $\mathbb EQ_x<\infty$ implying also $Q_x<\infty$ almost surely.  Workload conservation therefore gives
\[
    \tau(x)=x+\sum_{v=1}^{Q_x}B_v<\infty
    \quad\text{almost surely}.
\]

Fix $ b >0$.
Choose $0<\theta<\min\{\zeta, b \}$
sufficiently small that $\rho(\theta)<1$,
and then choose $\eta>0$ sufficiently
small that
\[
    2\eta<\zeta,
    \qquad
    \kappa
    \equiv
    \sqrt{M_B(2\eta)\rho(\theta)}<1,
    \qquad
    \beta\equiv\eta+\theta/2<b.
\]
For every $q\geq1$, Cauchy--Schwarz and
\eqref{eq: exponential bound} give
\[
\begin{aligned}
    \mathbb Ee^{\eta\sum_{v=1}^{q}B_v}
      \mathbf1_{\{Q_x=q\}}
    &\leq M_B^{q/2}(2\eta)
    \sqrt{\mathbb P(Q_x= q)}\leq
    M_B^{q/2}(2\eta)
    \sqrt{\mathbb P(Q_x\geq q)}\leq e^{\theta x/2}\kappa^q.
\end{aligned}
\]
Using workload conservation and summing
over the possible values $q=0,1,\ldots$
of $Q_x$, with the $q=0$ contribution
bounded by $e^{\eta x}$, we obtain
\[
\begin{aligned}
    \mathbb Ee^{\eta\tau(x)}
    &\leq
    e^{\eta x}
    \left(
      1+e^{\theta x/2}
      \sum_{q=1}^{\infty}\kappa^q
    \right)\leq
    \frac{e^{\beta x}}{1-\kappa}.
\end{aligned}
\]
In particular,
\begin{equation*}
    \mathbb E\tau^{2d}(x)
    \leq
    \frac{(2d)!}{\eta^{2d}(1-\kappa)}
    e^{\beta x}.
\end{equation*}

The same tail bound controls the customer
count. Since $N_x=Q_x+1$,
\[
\begin{aligned}
    \mathbb EN_x^2
    &=
    \sum_{q=0}^{\infty}
    (2q+1)\mathbb P(Q_x\geq q)\leq
    e^{\theta x}
    \sum_{q=0}^{\infty}(2q+1)\rho^q(\theta)
    =
    \mathcal C_\theta e^{\theta x},
\end{aligned}
\]
where
$\mathcal C_\theta=(1+\rho(\theta))/(1-\rho(\theta))^2$.

The argument used in Step~4 of the proof
of Theorem~\ref{thm:general-service-approximation}
also applies to a deterministic initial
workload $x$.
It bounds the following idle period by
the interarrival time during which the
busy period ends and uses independence
from the preceding services and interarrivals.
Consequently,
\[
    M_{j,\ell,r}(x)
    \leq
    \mu_r\,\mathbb EN_x\tau^d(x)
    \leq
    \mu_r
    \sqrt{\mathbb EN^2_x
    \mathbb E\tau^{2d}(x)},
\]
where the last inequality is Cauchy--Schwarz.
The bound also holds for $r=0$, with
$\mu_0=1$.

Combining the preceding estimates yields
\[
    M_{j,\ell,r}(x)
    \leq
    \mu_r
    \left[
      \frac{\mathcal C_\theta(2d)!}
           {\eta^{2d}(1-\kappa)}
    \right]^{1/2}
    e^{(\theta+\beta)x/2}
    \leq K_b e^{bx},
\]
because both $\theta<b$ and $\beta<b$.
The constant $K_b$ is finite and
independent of $x$.
This argument includes $d=0$.

Finally, for any $\sigma>0$, apply this
bound with $b=\sigma/2$ to obtain
\[
    H_{j,\ell,r}(\sigma)
    \leq
    K_{\sigma/2}
    \int_0^\infty e^{-\sigma x/2}\,\mathrm dx
    =
    \frac{2K_{\sigma/2}}{\sigma}
    <\infty.
\]
This proves the lemma.
\hfill$\blacksquare$

\subsection{Proof of Lemma~\ref{lem:mixed-transform-analytic}}

Write $M=M_{j,\ell,r}$ and
$\psi=\psi_{j,\ell,r}$, and define
\[
    G(z)\equiv\mathbb EM(z+B).
\]
We first verify that the Laplace transforms
of $M$, $\psi$ and $G$ are finite at every
positive real argument.
For $M$, this follows from
Lemma~\ref{lem:finite-mixed-transform}.
Since the renewal-type equation~\eqref{eq:mixed-renewal} gives
$0\leq\psi\leq M$ and hence the same holds for $\psi$.

For $G$, fix $\sigma>0$ and choose
$0<b<\min\{\sigma,\zeta\}$.
The bound in
Lemma~\ref{lem:finite-mixed-transform}
gives 
\[
    G(z)
    \leq K_b e^{bz}\mathbb Ee^{bB}.
\]
The service time exponential moment is finite
because $b<\zeta$. Hence
\[
    T_{j,\ell,r}(\sigma)
    \leq
    \frac{K_b\mathbb Ee^{bB}}{\sigma-b}
    <\infty.
\]

Now let $f$ denote any of the three
nonnegative functions $M$, $\psi$ and $G$.
On a compact subset of $\mathbb C_+$,
choose $\varepsilon>0$ such that
$\Re\omega\geq\varepsilon$ throughout
that subset.
For every nonnegative integer $v$,
\[
\begin{aligned}
    \left|
    \frac{\partial^v}{\partial\omega^v}
    \bigl[e^{-\omega t}f(t)\bigr]
    \right|
    &=
    t^v e^{-(\Re\omega)t}f(t)\leq
    C_{\varepsilon,v}
    e^{-\varepsilon t/2}f(t),
\end{aligned}
\]
where
\[
    C_{\varepsilon,v}
    \equiv
    \sup_{t\geq0}t^v e^{-\varepsilon t/2}
    <\infty.
\]
The majorant is integrable by the finiteness
of the corresponding Laplace transform
at $\varepsilon/2$.
Differentiation under the integral is
therefore justified locally throughout
$\mathbb C_+$.
Thus all three transforms are analytic there,
and
\[
    \frac{\mathrm d^v}{\mathrm d\omega^v}
    \int_0^\infty e^{-\omega t}f(t)\,\mathrm dt
    =
    (-1)^v\int_0^\infty
    t^v e^{-\omega t}f(t)\,\mathrm dt.
\]
Taking $f=M$ and $f=G$ gives the two
asserted differentiation formulas.
\hfill$\blacksquare$

\subsection{Proof of Lemma~\ref{lem:terminal-transform}}

Recall that
\[
    e_r(x)
    =
    \mathbb E(C-x)^r\mathbf1_{\{C\geq x\}},
    \qquad
    E_r(\omega)
    =
    \int_0^\infty e^{-\omega x}e_r(x)\,\mathrm dx.
\]
The integrand defining $e_r$ is understood
to be zero on $\{C<x\}$.
With $\mu_0=1$, we have
$0\leq e_r(x)\leq\mu_r$ for every $r\geq0$.
For $\sigma=\Re\omega>0$,
\[
    \mathbb E\int_0^C
    |e^{-\omega x}|(C-x)^r\,\mathrm dx
    \leq
    \mu_r\int_0^\infty e^{-\sigma x}\,\mathrm dx
    =
    \frac{\mu_r}{\sigma}<\infty.
\]
Fubini's theorem therefore gives
\[
    E_r(\omega)
    =
    \mathbb E
      \int_0^C e^{-\omega x}(C-x)^r\,\mathrm dx
.
\]

For $r=0$, direct integration yields
\[
    E_0(\omega)
    =
    \mathbb E\left[
      \frac{1-e^{-\omega C}}{\omega}
    \right]
    =
    \frac{1-\gamma(\omega)}{\omega}.
\]
For $r\geq1$ and fixed $c>0$,
integration by parts gives
\[
\begin{aligned}
    \int_0^c e^{-\omega x}(c-x)^r\,\mathrm dx
    &=
    \left[
      -\frac{e^{-\omega x}(c-x)^r}{\omega}
    \right]_{x=0}^{x=c}-
    \frac r\omega
    \int_0^c e^{-\omega x}(c-x)^{r-1}\,\mathrm dx\\
    &=
    \frac{c^r}{\omega}
    -
    \frac r\omega
    \int_0^c e^{-\omega x}(c-x)^{r-1}\,\mathrm dx.
\end{aligned}
\]
Taking $c=C$ and then expectations proves
\[
    E_r(\omega)
    =
    \frac{\mu_r}{\omega}
    -
    \frac r\omega E_{r-1}(\omega).
\]

To establish analyticity and differentiation,
consider any compact subset of $\mathbb C_+$,
and choose $\varepsilon>0$ such that
$\Re\omega\geq\varepsilon$ throughout
that subset.
For every nonnegative integer $v$,
\[
    \left|
    \frac{\partial^v}{\partial\omega^v}
    \bigl[e^{-\omega x}e_r(x)\bigr]
    \right|
    \leq
    \mu_r x^v e^{-\varepsilon x}.
\]
This majorant is integrable because
\[
    \int_0^\infty
    \mu_r x^v e^{-\varepsilon x}\,\mathrm dx
    =
    \frac{\mu_r v!}{\varepsilon^{v+1}}
    <\infty.
\]
Differentiation under the integral is
therefore justified locally throughout
$\mathbb C_+$.
Consequently, $E_r$ is analytic there and
\[
    E_r^{(v)}(\omega)
    =
    (-1)^v\int_0^\infty
    x^v e^{-\omega x}e_r(x)\,\mathrm dx.
\]
No moments of $C$ beyond order $r$
are required for these derivatives. \hfill$\blacksquare$

\subsection{Proof of Lemma~\ref{lem:common-kernel}}
Since $(\zeta-\omega)^m$ and $S(\omega)$ are
polynomials and $\gamma$ is analytic in
$\mathbb C_+$, the function
\[
    D(\omega)
    =
    (\zeta-\omega)^m-\gamma(\omega)S(\omega)
\]
is analytic there. The service time LST is rational:
\[
    \mathbb Ee^{-sB}
    =
    \sum_{\iota=1}^{K}
    p_\iota
    \left(\frac{\zeta}{\zeta+s}\right)^{n_\iota+1}
    =
    \frac{S(-s)}{(\zeta+s)^m},
    \qquad \Re s>-\zeta.
\]
In the notation of Cohen's
Section~II.5.10~\cite[pp.~322-323]{Cohen1982},
take
\[
    \alpha(s)\equiv\gamma(s),
    \qquad
    \beta_1(s)\equiv S(-s),
    \qquad
    \beta_2(s)\equiv(\zeta+s)^m.
\]
Here $\beta_2$ is monic of degree $m$,
$\deg\beta_1\leq m-1$, and
\[
    \beta_1(-\zeta)=p_K\zeta^m>0.
\]
Thus the numerator and denominator have no
common factor, and the reduced denominator
has degree $m$.
The additional condition in Cohen's footnote
is also satisfied: the only zero of $\beta_2$
is $-\zeta$, whereas
$\alpha(\zeta)=\gamma(\zeta)>0$.

With Cohen's auxiliary parameter set
equal to one, the numerator in his
equation~(5.185) becomes
\[
    \beta_2(s)-\beta_1(s)\alpha(-s)
    =
    D(-s).
\]
Our stability assumption
$\mathbb EB/\mathbb EC<1$
is precisely the condition required
in Cohen's root-counting argument.
Therefore, there are 
exactly $m$ zeros in $\Re s<0$, counted
with multiplicity.
The substitution $\omega=-s$ preserves
multiplicities and shows that $D(\cdot)$ has exactly
$m$ zeros in $\mathbb C_+$.

Finally, if $D(\xi)=\gamma(\xi)=0$, then
\[
    0=D(\xi)=(\zeta-\xi)^m,
\]
so $\xi=\zeta$. This contradicts
$\gamma(\zeta)=\mathbb Ee^{-\zeta C}>0$.
Hence $D(\cdot)$ and $\gamma(\cdot)$ have no common zero
in $\mathbb C_+$.
\hfill$\blacksquare$

\subsection{Proof of Lemma~\ref{lem:coefficient-matrix-non-singular}}
Since $\sum_{a=1}^{s}q_a=m$, the matrix
$\mathsf M$ is square. It therefore suffices
to show that its nullspace contains only
the zero vector.

Let $u=(u_0,\ldots,u_{m-1})^{\mathsf T}$
satisfy $\mathsf M u=0$. Thus 
\[
    \sum_{v=0}^{m-1}
    b_v^{(d)}(\xi_a)u_v=0,
    \qquad
    a=1,\ldots,s,\quad d=0,\ldots,q_a-1.
\]
Define the polynomial
\[
    Q_u(\omega)
    \equiv
    \sum_{\iota=1}^{K}
    p_\iota\zeta^{n_\iota+1}
    \sum_{v=0}^{n_\iota}
    \frac{(-1)^v}{v!}
    (\zeta-\omega)^{m-n_\iota-1+v}u_v.
\]
For $0\leq v\leq n_\iota$, its exponents satisfy
\[
    0\leq m-n_\iota-1+v\leq m-1.
\]
Consequently, $Q_u$ is a polynomial of degree
at most $m-1$.

By the definition of $b_v$, regrouping the
finite sums gives
\[
    \gamma(\omega)Q_u(\omega)
    =
    \sum_{v=0}^{m-1}b_v(\omega)u_v.
\]
Since the $u_v$ are constants, the homogeneous
equations imply
\[
    (\gamma Q_u)^{(d)}(\xi_a)=0,
    \qquad d=0,\ldots,q_a-1.
\]
Thus $\gamma Q_u$ vanishes to order at least
$q_a$ at $\xi_a$.

By Lemma~\ref{lem:common-kernel},
$\gamma(\xi_a)\neq0$. Hence $1/\gamma$ is
analytic in a neighborhood of $\xi_a$.
Multiplication by this analytic reciprocal
shows that
\[
    Q_u=\frac{\gamma Q_u}{\gamma}
\]
also vanishes to order at least $q_a$ at
$\xi_a$. Therefore,
\[
    (\omega-\xi_a)^{q_a}
    \quad\text{divides}\quad Q_u(\omega).
\]
The points $\xi_1,\ldots,\xi_s$ are distinct,
so these factors are pairwise coprime and hence
\[
    \prod_{a=1}^{s}(\omega-\xi_a)^{q_a}
    \quad\text{divides}\quad Q_u(\omega).
\]
This product has degree
$\sum_{a=1}^{s}q_a=m$, whereas $Q_u$ has
degree at most $m-1$. It follows that
\[
    Q_u\equiv0.
\]

It remains to show that this polynomial
identity forces $u=0$. Set $z=\zeta-\omega$.
Then
\[
    Q_u(\zeta-z)
    =
    \sum_{\iota=1}^{K}
    p_\iota\zeta^{n_\iota+1}
    \sum_{v=0}^{n_\iota}
    \frac{(-1)^v}{v!}
    z^{m-n_\iota-1+v}u_v.
\]
Fix $q\in\{0,\ldots,m-1\}$. A term contributes
to the coefficient of $z^q$ only if
\[
    v=q-(m-n_\iota-1).
\]
For $\iota=K$, we have $n_K=m-1$, so this
condition becomes $v=q$. The corresponding
contribution is
\[
    p_K\zeta^m\frac{(-1)^q}{q!}u_q.
\]
For $\iota<K$, the strict inequality
$n_\iota<n_K$ gives $m-n_\iota-1\geq1$.
Every contribution from such a component
therefore involves an index $v\leq q-1$.
Thus the coefficient of $z^q$ has the form
\[
    p_K\zeta^m\frac{(-1)^q}{q!}u_q
    +
    \sum_{v=0}^{q-1}\alpha_{q,v}u_v,
\]
for suitable constants $\alpha_{q,v}$.
For $q=0$, the latter sum is empty.

Since $Q_u(\zeta-z)$ is the zero polynomial,
all these coefficients vanish. The constant
coefficient gives
\[
    p_K\zeta^m u_0=0,
\]
and hence $u_0=0$. Suppose inductively that
$u_0=\cdots=u_{q-1}=0$. The coefficient of
$z^q$ then reduces to
\[
    p_K\zeta^m\frac{(-1)^q}{q!}u_q=0.
\]
Its pre-factor is nonzero because $p_K>0$
and $\zeta>0$, so $u_q=0$.
Induction yields
\[
    u_0=\cdots=u_{m-1}=0.
\]

The square matrix $\mathsf M$ therefore has
trivial nullspace and is non-singular.
Consequently, the associated linear system
has a unique solution for every right-hand
side.\hfill$\blacksquare$

\section{Conclusion}
\label{sec: conclusion}

To the best of our knowledge, this is the
first constructive method for evaluating
the complete-cycle moments entering
Iglehart's variance constant for the
integrated workload of the single-server queue under general renewal
arrivals.
These include mixed moments of busy period
workload functionals and the duration
of the following idle period.
The method provides exact computations
for common-rate finite Erlang-mixture
services and convergent approximations
for general service distributions under
the stated moment conditions.

A next step is to turn this characterization
into an efficient numerical procedure.
Explicit approximation-error bounds would
allow the truncation level and Erlang mixture
to be selected according to a prescribed accuracy,
while accounting for the dimension and numerical
conditioning of the common linear system.
Existing tools for fitting the service time
distribution include the phase-type EM approach
of Asmussen, Nerman and
Olsson~\cite{AsmussenNermanOlsson1996}
and the common-rate mixed-Erlang moment-matching
approach of Cossette et al.~\cite{Cossette2017}.
The systematic structure of the recursion
also motivates an automatic or symbolic
implementation, extending the calculations
illustrated for the $G/M/1$ queue.
Sharper moment conditions for products involving
the following idle period remain another
question for further study.

Further extensions could investigate broader
phase-type service distributions and arrivals
with dependence, such as Markov-renewal or
Markovian arrival processes.
The former would require adapting  the present
linear-system construction to multiple service
rates and a more general phase structure.
The latter would require tracking the arrival
state and developing a corresponding system
of transform equations.

Another direction is to develop analogous
methods for joint moments of integrated
powers of the queue-length process and
the following idle-period duration.
Such moments enter the regenerative
variance constants considered by
Iglehart~\cite[Theorem~4.1(b) and
Section~7, remark~(v)]{Iglehart1971}.
This would complement the tail asymptotics,
moment-finiteness results, and central
limit theorem obtained by Kulik and
Palmowski~\cite{KulikPalmowski2005}
for the busy-period queue-length area.
Unlike the workload, the queue-length
process generally depends on the service
discipline, even among work-conserving
disciplines.
A corresponding moment recursion would
therefore need to account for the chosen
discipline and its effect on service
completions.

\paragraph*{Acknowledgments.}
We warmly thank Hélène Guérin and
Jean-François Renaud for the stimulating
and enjoyable discussions during
the early stages of this work.

\paragraph*{Declaration of generative AI use.}
During the preparation of this
manuscript, the authors used ChatGPT Edu, GPT-6.1 Sol (OpenAI)
for language editing, improving the clarity
and organization of mathematical arguments,
and assistance with LaTeX formatting.
All AI-assisted suggestions were critically
evaluated, verified, and revised by the
authors, who take full responsibility
for the content of the manuscript.

\end{document}